\documentclass[hidelinks,onefignum,onetabnum]{siamart251216}
\usepackage{amssymb}
\usepackage{mathtools}
\usepackage{mathrsfs}
\usepackage{bm}
\usepackage{graphicx}
\usepackage{tcolorbox}
\newtcolorbox{methodbox}[1]{width=0.318\textwidth, nobeforeafter, box align=bottom, title={#1}, halign title=center,
    fonttitle=\small, coltitle=black, colbacktitle=black!7, colback=white, colframe=black!45, boxrule=0.5pt, titlerule=0.4pt,
    arc=2.5pt, boxsep=0pt, left=2pt, right=2pt, top=3pt, bottom=3pt, toptitle=2.5pt, bottomtitle=2.5pt, halign=flush left}
\newsiamthm{thm}{Theorem}
\newsiamthm{prop}{Proposition}
\newsiamthm{lem}{Lemma}
\newsiamthm{cor}{Corollary}
\newsiamremark{rem}{Remark}
\newsiamthm{defi}{Definition}
\newsiamthm{ass}{Assumption}
\headers{A geometric-SAV approach for geometric flows}{W. Bao, Y. Li, and Q. Zhao}
\title{A geometric scalar auxiliary variable approach for geometric flows}
\author{Weizhu Bao\thanks{Department of Mathematics, National University of Singapore, Singapore 119076 (\email{matbaowz@nus.edu.sg}).}
\and Yifei Li\thanks{Department of Mathematics, Southern University of Science and Technology, Shenzhen 518055, China (\email{liyf3@sustech.edu.cn}).}
\and Quan Zhao\thanks{School of Mathematical Sciences, University of Science and Technology of China, Hefei 230026, China (\email{quanzhao@ustc.edu.cn}).}}

\numberwithin{equation}{section}

\begin{document}
\maketitle
\begin{abstract}
    It has been a long-standing problem to design numerical methods for geometric flows that are linear, high-order in time and unconditionally energy-stable, maintain good mesh quality, and admit a rigorous error analysis. In this paper, we propose a geometric scalar auxiliary variable (geometric-SAV) approach to develop such methods. The key idea is to quadratize the total energy with a scalar auxiliary variable and use its evolution equation to establish the energy stability, which is independent of the computation of geometric quantities and the choice of tangential velocity. Thus the geometric equations and tangential velocities of existing methods can be directly adopted without losing the energy stability, and their error analysis can also be utilized. For the mean curvature flow, we construct a linear, uniquely solvable, second-order in time and unconditionally energy-stable full discretization, and establish its optimal error bounds. We then extend the geometric-SAV approach to the anisotropic mean curvature flow and surface diffusion. Numerical results are reported to demonstrate the accuracy, energy stability and good mesh quality of the proposed methods.
\end{abstract}

\section{Introduction}\label{sec: intro}

Geometric flows, such as the mean curvature flow, surface diffusion, the Willmore flow and the Gauss curvature flow, describe the evolution of curves and surfaces driven by their shape in two dimensions and three dimensions, respectively. They arise in a wide range of applications in materials science, biology and image processing \cite{Mullins1957,Thompson2012,Helfrich1973,DDE2005Acta}. Many geometric flows are gradient flows. 

Let $\Gamma:=\Gamma(t)$ be a closed curve in $\mathbb{R}^2$ or a closed surface in $\mathbb{R}^3$ with outward unit normal vector $\boldsymbol{n}$. The energy and its first variation are given by~\cite{JiangZhao2019,BGN2020Handbook}
\begin{equation}\label{eq: intro-W}
    W(\Gamma):=\int_\Gamma f,\qquad \mu:=\frac{\delta W(\Gamma)}{\delta\Gamma},
\end{equation}
where $f$ is the energy density. Then the $L^2$- and $H^{-1}$-gradient flows of $W(\Gamma)$ are given as \cite{DDE2005Acta,BGN2020Handbook}
\begin{equation}\label{eq: intro-gf}
    V=-\mu\qquad\text{and}\qquad V=\Delta_{\Gamma}\mu,
\end{equation}
respectively, where $V$ denotes the normal velocity of $\Gamma(t)$ and $\Delta_{\Gamma}$ is the Laplace--Beltrami operator on $\Gamma(t)$. For example,
\begin{itemize}
    \item the mean curvature flow, i.e. $f=1$ and thus $\mu=H$ is the mean curvature and $V=-H$ is the $L^2$-gradient flow of $W(\Gamma)$ \cite{Huisken1984JDG,Mantegazza2011};
    \item the surface diffusion, i.e. $f=1$ and thus $\mu=H$ is the mean curvature and $V=\Delta_{\Gamma} H$ is the $H^{-1}$-gradient flow of $W(\Gamma)$ \cite{Mullins1957};
    \item the anisotropic mean curvature flow, i.e. $f=\gamma(\boldsymbol{n})$ with $\gamma(\cdot)$ the anisotropic surface energy density and $V=-\mu$ is the $L^2$-gradient flow of $W(\Gamma)$ \cite{BGN2008NManiso,JiangZhao2019}; 
    \item the anisotropic surface diffusion,  i.e. $f=\gamma(\boldsymbol{n})$ and $V=\Delta_{\Gamma} \mu$ is the $H^{-1}$-gradient flow of $W(\Gamma)$ \cite{BGN2008NManiso,JiangZhao2019};
    \item the Willmore flow, i.e. $f=\frac12H^2$ and  $V=-\mu$ is the $L^2$-gradient flow of $W(\Gamma)$ \cite{Helfrich1973,KLL2021Willmore};
    \item the Gauss curvature flow, i.e. $f=\frac12H$ and thus $\mu = K$ is the Gauss curvature and $V=-K$ is the $L^2$-gradient flow of $W(\Gamma)$   \cite{BaoLiWang2025Willmore}.
\end{itemize}
The energy dissipates along these flows, i.e., $\frac{\mathrm{d}}{\mathrm{d}t} W(\Gamma(t))\leq0$. Thus it is desirable to develop energy-stable methods, which preserve the energy dissipation at the fully discrete level.

Various finite element methods (FEMs) have been developed for geometric flows. The first FEM for the mean curvature flow was proposed by Dziuk \cite{Dziuk1991NM}. To improve the mesh quality, Elliott and Fritz introduced a tangential velocity based on the DeTurck trick \cite{ElliottFritz2016,ElliottFritz2017}, and Hu and Li introduced the minimal deformation rate (MDR) tangential velocity \cite{HuLi2022NM}. The parametric finite element method (PFEM) of Barrett, Garcke and N\"urnberg (BGN) \cite{BGN2007JCP,BGN2008JCP} maintains good mesh quality by its implicit BGN tangential velocity and is unconditionally energy-stable, and its convergence for the mean curvature flow was recently established \cite{Li2026BGNcurve,Li2026BGNsurf}. However, it is only first-order in time. Kov\'acs, Li and Lubich proposed an FEM based on the evolution equations of the normal vector and the mean curvature \cite{KLL2019NM}, which is linear and high-order in time and admits the first rigorous proof of convergence for the mean curvature flow of closed surfaces, but its energy stability is not clear. This method was subsequently extended to the Willmore flow and surface diffusion \cite{KLL2021Willmore}, and to the anisotropic mean curvature flow \cite{DGK2025}. High-order in time and energy-stable methods were developed by using Lagrange multipliers \cite{GJSZ2025SISC,KLL2026LM}, the continuous Petrov--Galerkin method \cite{ZhangAndrewsFarrell2026} and local pullback flow maps \cite{BaoLiWang2026}, but nonlinear equations need to be solved. Therefore, it is highly important to design an FEM that is energy-stable, linear and high-order in time, maintains good mesh quality, and admits a rigorous error analysis.

The main difficulty is to combine the energy stability with linear and high-order discretizations in time. To illustrate this difficulty, we recall that the energy $W(\Gamma)=\int_\Gamma f$ satisfies the transport theorem \cite{BGN2020Handbook,BaoLiWang2025Willmore}
\begin{equation}\label{eq: intro-transport}
    \frac{\mathrm{d}}{\mathrm{d}t}\int_{\Gamma}f=\int_{\Gamma}\partial_tf+\int_{\Gamma}f\,\nabla_{\Gamma}\boldsymbol{X}:\nabla_{\Gamma}\partial_t\boldsymbol{X},
\end{equation}
where $\boldsymbol{X}$ is the parameterization of $\Gamma$, and $\nabla_{\Gamma}$ is the surface gradient. The first term is the change of the energy density, and the second term represents the change of the domain. At the fully discrete level, the two terms have to be controlled separately.

The change of the energy density can be controlled by evolution equations. For the Willmore flow with $f=\frac12H^2$, it is $\int_\Gamma H\,\partial_tH$, which is controlled by the evolution equation of $H$. Based on it, Bao and Li proposed an energy-stable PFEM for planar curves \cite{BaoLi2025SINUM}, which was further extended to surfaces and the Gauss curvature flow with $f=\frac12H$ \cite{BaoLiWang2025Willmore}, and to other tangential velocities \cite{GNZ2025JSC,GNZ2026SISC}. Since the success for the Willmore flow, evolution equations have also been recognized as an important tool for designing energy-stable methods. Based on this observation, the geometric-IEQ approach was recently proposed for a general $f$ \cite{GLNZ2026IEQ}. It rewrites the energy density as $f=\frac12\lambda^2$, where the nonlinearity is absorbed into the auxiliary variable $\lambda$, and then the change of the energy density $\int_\Gamma\lambda\,\partial_t\lambda$ is controlled by the evolution equation of $\lambda$. This has the same form as the invariant energy quadratization (IEQ) approach \cite{Yang2016JCP,YangZhaoWangShen2017M3AS}, where the evolution equation of the auxiliary variable can be discretized by linear and high-order methods in time. Thus the difficulty does not lie in the change of the energy density.

The change of the domain can be controlled by the geometric inequality. However, this inequality is the essential difficulty in combining the energy stability with linear and high-order discretizations in time. To see this, for $f=1$, where the first term in \eqref{eq: intro-transport} vanishes, the geometric inequality in the BGN method reads \cite{BGN2008JCP}
\begin{equation}\label{eq: intro-ineq}
    \int_{\Gamma^m}\nabla_{\Gamma^m}\boldsymbol{X}^{m+1}:\nabla_{\Gamma^m}(\boldsymbol{X}^{m+1}-\boldsymbol{X}^m)\geq|\Gamma^{m+1}|-|\Gamma^m|,
\end{equation}
where $\Gamma^m$ is the discrete surface at $t_m$ with the parameterization $\boldsymbol{X}^m$. By using this inequality, the PFEM of BGN was proven to be unconditionally energy-stable for the mean curvature flow and surface diffusion \cite{BGN2007JCP,BGN2008JCP}. Subsequently, energy-stable PFEMs have been developed for anisotropic flows \cite{BGN2008NManiso,BaoJiangLi2023SINUM,BaoLi2023SISC,BaoLi2025MCOM}, and with the BGN, the MDR and other tangential velocities \cite{GGLT2026SISC,GaoLiTang2026,LZ26}. For a general $f$, the energy density is rewritten as $f=\frac12\lambda^2$ in the geometric-IEQ approach, and the second term becomes $\frac12\int_\Gamma\lambda^2\,\nabla_{\Gamma}\boldsymbol{X}:\nabla_{\Gamma}\partial_t\boldsymbol{X}$. Thus it is controlled by a weighted version of \eqref{eq: intro-ineq} \cite{GLNZ2026IEQ}
\begin{equation}\label{eq: intro-ineq-w}
    \int_{\Gamma^m}(\lambda^{m+1})^2\,\nabla_{\Gamma^m}\boldsymbol{X}^{m+1}:\nabla_{\Gamma^m}(\boldsymbol{X}^{m+1}-\boldsymbol{X}^m)\geq\int_{\Gamma^{m+1}}(\lambda^{m+1})^2-\int_{\Gamma^m}(\lambda^{m+1})^2.
\end{equation}
Here the weight $\lambda^{m+1}$ has to be implicit, so that \eqref{eq: intro-ineq-w} can be combined with the change of the energy density. Moreover, the difference $\boldsymbol{X}^{m+1}-\boldsymbol{X}^m$ in \eqref{eq: intro-ineq} and \eqref{eq: intro-ineq-w} arises from the backward Euler method. Therefore, it is difficult to construct linear and high-order methods in time by using the geometric inequality. In addition, special geometric equations have to be chosen such that the structure in \eqref{eq: intro-ineq-w} appears. Since the evolution equations in \cite{KLL2019NM} do not have this structure, the error analysis in \cite{KLL2019NM} cannot be directly applied to the geometric-IEQ approach \cite{GLNZ2026IEQ}.

The main objective of this paper is to develop linear, high-order in time and energy-stable methods for geometric flows, which admit a rigorous error analysis. To this end, we establish the energy stability without using any geometric inequality. Our key idea is to consider the two terms in \eqref{eq: intro-transport} as a whole, and control them by an evolution equation. Therefore, we introduce $r(t):=\sqrt{W(\Gamma(t))}$ to represent the total energy as $W(\Gamma)=r^2$, and use its evolution equation to establish the energy stability. More precisely, by $\frac{\mathrm{d}}{\mathrm{d}t} W(\Gamma(t))=\int_{\Gamma(t)}\mu V$, the evolution equation of $r$ is derived, and the $L^2$-gradient flow $V=-\mu$ in \eqref{eq: intro-gf} is reformulated as
\begin{equation}\label{eq: intro-sav}
    V=-\frac{r}{\sqrt{W(\Gamma(t))}}\,\mu,\qquad \frac{\mathrm{d}}{\mathrm{d}t} r=\frac{1}{2\sqrt{W(\Gamma(t))}}\int_{\Gamma(t)}\mu V,
\end{equation}
which immediately yields the energy dissipation
\begin{equation}\label{eq: intro-r-law}
    \frac{\mathrm{d}}{\mathrm{d}t} r^2=-\int_{\Gamma(t)}V^2\leq0.
\end{equation}
Since the change of the domain is absorbed into the evolution equation of $r$, the geometric inequality is not needed at all, and linear and high-order discretizations in time can be applied. More importantly, the energy dissipation \eqref{eq: intro-r-law} only depends on $V$ and $r$, no matter which geometric equations are used in the computation of geometric quantities and which tangential velocity is used in the surface update. The reformulation \eqref{eq: intro-sav} has the same form as the scalar auxiliary variable (SAV) approach \cite{ShenXuYang2018JCP,ShenXuYang2019SIREV}, see also \cite{LiYan2026,Sakakibara2026} for planar curves. Thus we call the whole approach the geometric-SAV approach.

Based on the geometric-SAV approach, we propose a full discretization of the mean curvature flow by adopting the evolution equations in \cite{KLL2019NM} for the computation of geometric quantities, which is linear, second-order in time and unconditionally energy-stable. Moreover, the error analysis in \cite{KLL2019NM,KLL2026LM} can be directly utilized, and we only need to estimate $V$ and $r$ to establish the optimal error bounds. To the best of our knowledge, this is the first linear, second-order in time and energy-stable method for the mean curvature flow with a rigorous error analysis. Furthermore, in the geometric-SAV approach, \emph{any geometric equations} and \emph{any tangential velocities} can be adopted without losing the energy stability. In particular, good mesh quality can be maintained by the MDR or the BGN tangential velocity, and the extension to the anisotropic mean curvature flow and surface diffusion is straightforward. The geometric-SAV approach also sheds light on the design of energy-stable methods for other PDEs on evolving surfaces.

The rest of this paper is organized as follows. In Section~\ref{sec: formulation}, we introduce the geometric-SAV approach for the mean curvature flow, and propose a linear second-order energy-stable full discretization. In Section~\ref{sec: error}, we establish its optimal error bounds. In Section~\ref{sec: ext}, we extend the geometric-SAV approach to other geometric flows, including the anisotropic mean curvature flow and surface diffusion. Numerical results are reported in Section~\ref{sec: num}, and some conclusions are drawn in Section~\ref{sec: concl}.

\section{A geometric-SAV approach for mean curvature flow}\label{sec: formulation}

In this section, we introduce the geometric-SAV approach for the mean curvature flow, and propose a linear second-order energy-stable full discretization.

\subsection{The mean curvature flow}\label{sec: mcf}

Let $\Gamma:=\Gamma(t)\subset\mathbb{R}^d$ ($d=2,3$) be a closed orientable evolving surface for $t\in[0,T]$, and $\boldsymbol{n}$ be the outward unit normal vector of $\Gamma(t)$. The parameterization of $\Gamma(t)$ is given by $\boldsymbol{X}(\boldsymbol{\rho},t)$ as follows:
\begin{equation*}
    \boldsymbol{X}(\cdot,t):\ \Gamma_0\to\mathbb{R}^d,\qquad (\boldsymbol{\rho},t)\mapsto\boldsymbol{X}(\boldsymbol{\rho},t),
\end{equation*}
where $\Gamma_0:=\Gamma(0)$ is the initial surface and $\boldsymbol{X}(\boldsymbol{\rho},0)=\boldsymbol{\rho}$ for $\boldsymbol{\rho}\in\Gamma_0$. A function $f$ on $\Gamma(t)$ is identified with $f(\boldsymbol{X}(\boldsymbol{\rho},t),t)$ on $\Gamma_0$, and thus $\partial_t f$ denotes its time derivative for fixed $\boldsymbol{\rho}\in\Gamma_0$. The (full) velocity and the normal velocity of $\Gamma(t)$ are given as $\boldsymbol{v}:=\partial_t\boldsymbol{X}$ and $V:=\boldsymbol{v}\cdot\boldsymbol{n}$, respectively.

Denote by $\nabla_{\Gamma}$, $\nabla_{\Gamma}\cdot$ and $\Delta_{\Gamma}:=\nabla_{\Gamma}\cdot\nabla_{\Gamma}$ the surface gradient, the surface divergence and the Laplace--Beltrami operator on $\Gamma(t)$, respectively \cite{BGN2020Handbook}. For a vector-valued function $\boldsymbol f=(f_1,\dots,f_d)^T$, its surface Jacobian is $\nabla_{\Gamma}\boldsymbol f:=(\nabla_{\Gamma} f_1,\dots,\nabla_{\Gamma} f_d)^T\in\mathbb{R}^{d\times d}$. The second fundamental form $\boldsymbol{A}$ and the mean curvature $H$ are defined as
\begin{equation*}
    \boldsymbol{A}:=\nabla_{\Gamma}\boldsymbol{n}\in\mathbb{R}^{d\times d},\qquad H:={\rm tr}(\boldsymbol{A})=\nabla_{\Gamma}\cdot\boldsymbol{n}.
\end{equation*}
The mean curvature flow is given as \cite{Huisken1984JDG,Mantegazza2011}
\begin{equation}\label{eq: mcf-V}
    V=-H,\qquad \boldsymbol{v}=V\boldsymbol{n}, \qquad \partial_t \boldsymbol{X} = \boldsymbol{v}.
\end{equation}
Along the mean curvature flow, $\boldsymbol{n}$ and $H$ satisfy Huisken's evolution equations \cite{Huisken1984JDG,KLL2019NM}, and thus \eqref{eq: mcf-V} can be written as
\begin{equation}\label{eq: mcf}
    \left\{
    \begin{aligned}
        &V=-H,\\
        &\partial_t\boldsymbol{n}=\Delta_{\Gamma}\boldsymbol{n}+|\boldsymbol{A}|^2\boldsymbol{n},\\
        &\partial_tH=\Delta_{\Gamma} H+|\boldsymbol{A}|^2H,\\
        &\boldsymbol{v}=V\boldsymbol{n},\\
        &\partial_t\boldsymbol{X}=\boldsymbol{v},
    \end{aligned}
    \right.
\end{equation}
where $|\boldsymbol{A}|$ is the Frobenius norm of $\boldsymbol{A}$.

\subsection{The geometric-SAV formulation}\label{sec: sav-formulation}

To absorb the change of the domain, we introduce the scalar auxiliary variable $r(t):=\sqrt{|\Gamma(t)|}$. Noticing $\frac{\mathrm{d}}{\mathrm{d}t} r^2=\frac{\mathrm{d}}{\mathrm{d}t}|\Gamma(t)|=\int_{\Gamma(t)}HV$ \cite{Mantegazza2011}, the mean curvature flow $V=-H$ is reformulated as
\begin{subequations}\label{eq: partI}
    \begin{align}
        V&=-\frac{r}{\sqrt{|\Gamma(t)|}}\,H, \label{eq: partI-V}\\
        \frac{\mathrm{d}}{\mathrm{d}t} r&=\frac{1}{2\sqrt{|\Gamma(t)|}}\int_{\Gamma(t)}HV, \label{eq: partI-r}
    \end{align}
\end{subequations}
with $r(0)=\sqrt{|\Gamma_0|}$.

Denote by $L^2(\Gamma)$ the space of square-integrable functions on $\Gamma$, with the $L^2$-inner product and norm
\begin{equation*}
    (u,w)_\Gamma:=\int_\Gamma u\cdot w,\qquad \lVert u\rVert_{L^2(\Gamma)}:=(u,u)_\Gamma^{1/2}.
\end{equation*}
Then the Sobolev space $H^1(\Gamma)$ and its norm are given as
\begin{equation*}
    \begin{aligned}
        H^1(\Gamma)&:=\left\{u\in L^2(\Gamma)\,|\,\nabla_{\Gamma} u\in[L^2(\Gamma)]^d\right\},\\
        \lVert u\rVert_{H^1(\Gamma)}&:=\left(\lVert u\rVert^2_{L^2(\Gamma)}+\lVert \nabla_{\Gamma} u\rVert^2_{L^2(\Gamma)}\right)^{1/2}.
    \end{aligned}
\end{equation*}

Using \eqref{eq: mcf} and the SAV approach \eqref{eq: partI}, we obtain the following geometric-SAV weak formulation: Given the initial surface $\Gamma_0$, the normal vector $\boldsymbol{n}(0)$ and the mean curvature $H(0)$ of $\Gamma_0$, $r(0)=\sqrt{|\Gamma_0|}$, and $\boldsymbol{X}(\cdot,0)=\mathrm{id}_{\Gamma_0}$, for $t>0$, find $\boldsymbol{n}(\cdot,t)$, $H(\cdot,t)$, $V(\cdot,t)$, $r(t)$, $\boldsymbol{v}(\cdot,t)$ and $\boldsymbol{X}(\cdot,t)$ such that, for all $\boldsymbol{\omega}\in [H^1(\Gamma(t))]^d$, $\psi\in H^1(\Gamma(t))$ and $\varphi\in L^2(\Gamma(t))$,
\begin{subequations}\label{eq: sav}
    \begin{align}
        \shortintertext{\textit{Computation of geometric quantities:}}
        &\left(\partial_t\boldsymbol{n},\boldsymbol{\omega}\right)_{\Gamma(t)}+\left(\nabla_{\Gamma}\boldsymbol{n},\nabla_{\Gamma}\boldsymbol{\omega}\right)_{\Gamma(t)}=\left(|\boldsymbol{A}|^2\boldsymbol{n},\boldsymbol{\omega}\right)_{\Gamma(t)}, \label{eq: sav-n}\\
        &\left(\partial_t H,\psi\right)_{\Gamma(t)}+\left(\nabla_{\Gamma} H,\nabla_{\Gamma}\psi\right)_{\Gamma(t)}=\left(|\boldsymbol{A}|^2H,\psi\right)_{\Gamma(t)}; \label{eq: sav-H}\\
        \shortintertext{\textit{SAV approach:}}
        &\left(V,\varphi\right)_{\Gamma(t)}=-\frac{r}{\sqrt{|\Gamma(t)|}}\left(H,\varphi\right)_{\Gamma(t)}, \label{eq: sav-V}\\
        &\frac{\mathrm{d}}{\mathrm{d}t} r=\frac{1}{2\sqrt{|\Gamma(t)|}}\left(H,V\right)_{\Gamma(t)}; \label{eq: sav-r}\\
        \shortintertext{\textit{Surface update:}}
        &\boldsymbol{v}=V\boldsymbol{n},\qquad \partial_t\boldsymbol{X}=\boldsymbol{v}. \label{eq: sav-v}
    \end{align}
\end{subequations}

The energy dissipation of \eqref{eq: sav} only relies on the equations of $V$ and $r$ from the SAV approach \eqref{eq: partI}, and thus it is independent of the computation of geometric quantities and the surface update.
\begin{prop}[Energy dissipation]\label{prop: sav}
    Let $V$ and $r$ be given by a solution of \eqref{eq: sav}. Then it holds
    \begin{equation}\label{eq: energy}
        \frac{\mathrm{d}}{\mathrm{d}t} r^2=-\lVert V\rVert^2_{L^2(\Gamma(t))} \leq 0 .
    \end{equation}
\end{prop}
\begin{proof}
    Taking $\varphi=V$ in \eqref{eq: sav-V} and multiplying \eqref{eq: sav-r} by $2r$, we get the desired result.
\end{proof}

\subsection{A linear second-order energy-stable full discretization}\label{sec: full-scheme}

In what follows, we consider surfaces in $\mathbb{R}^3$. The results also hold for curves in $\mathbb{R}^2$.

Let $\Gamma_h^0$ be the piecewise polynomial interpolant of $\Gamma_0$ of degree $k$ associated with a quasi-uniform and shape-regular family of triangulations. Let $\mathbb{K}(\Gamma_h^0)$ and $I_h$ denote the Lagrange finite element space and interpolation operator of the same degree on $\Gamma_h^0$ \cite[Section~2.5]{Demlow2009}. For a finite element function $\boldsymbol{X}_h\in[\mathbb{K}(\Gamma_h^0)]^3$, the finite element space on the discrete surface $\Gamma_h:=\boldsymbol{X}_h(\Gamma_h^0)$ is defined as
\begin{equation*}
    \mathbb{K}(\Gamma_h):=\left\{u_h\circ\boldsymbol{X}_h^{-1}\,|\,u_h\in\mathbb{K}(\Gamma_h^0)\right\}.
\end{equation*}

Take $\tau>0$ as the uniform time step size and denote the discrete time levels as $t_m=m\tau$ for $m\geq0$. Let $\boldsymbol{X}^m$ be the approximation of $\boldsymbol{X}(\cdot,t_m)$, $\Gamma^m:=\boldsymbol{X}^m(\Gamma_h^0)$, and the extrapolated surface be
\begin{equation*}
    \widetilde{\Gamma}^{m+1}:=\widetilde{\boldsymbol{X}}^{m+1}(\Gamma_h^0)\qquad\text{with}\quad \widetilde{\boldsymbol{X}}^{m+1}:=2\boldsymbol{X}^m-\boldsymbol{X}^{m-1}.
\end{equation*}
Denote $\mathbb{K}^m:=\mathbb{K}(\Gamma^m)$ and $\widetilde{\mathbb{K}}^{m}:=\mathbb{K}(\widetilde{\Gamma}^{m})$.

Applying the BDF2 method in time as in \cite{KLL2026LM}, we propose the full discretization of \eqref{eq: sav} as follows: Given $\boldsymbol{n}_h^0$, $\boldsymbol{n}_h^1$, $H_h^0$, $H_h^1$, $r^0$, $r^1$, $\boldsymbol{v}_h^0$, $\boldsymbol{v}_h^1$, $\boldsymbol{X}^0$ and $\boldsymbol{X}^1$, for $m\geq1$, find $\boldsymbol{n}_h^{m+1}\in [\widetilde{\mathbb{K}}^{m+1}]^3$, $H_h^{m+1}\in \widetilde{\mathbb{K}}^{m+1}$, $V_h^{m+1}\in \widetilde{\mathbb{K}}^{m+1}$, $r^{m+1}\in\mathbb{R}$, $\boldsymbol{v}_h^{m+1}\in [\widetilde{\mathbb{K}}^{m+1}]^3$ and $\boldsymbol{X}^{m+1}\in[\widetilde{\mathbb{K}}^{m+1}]^3$ such that, for all $\varphi_h,\psi_h\in\widetilde{\mathbb{K}}^{m+1}$ and $\boldsymbol{\omega}_h,\boldsymbol{\eta}_h\in[\widetilde{\mathbb{K}}^{m+1}]^3$,
\begin{subequations}\label{eq: full}
    \begin{align}
        \shortintertext{\textit{Computation of geometric quantities:}}
        &\left(\frac{3\boldsymbol{n}_h^{m+1}-4\boldsymbol{n}_h^m+\boldsymbol{n}_h^{m-1}}{2\tau},\boldsymbol{\omega}_h\right)_{\widetilde{\Gamma}^{m+1}} +\left(\nabla_{\widetilde{\Gamma}^{m+1}}\boldsymbol{n}_h^{m+1},\nabla_{\widetilde{\Gamma}^{m+1}}\boldsymbol{\omega}_h\right)_{\widetilde{\Gamma}^{m+1}}\nonumber\\
        &\qquad=\left(|\widetilde {\boldsymbol{A}}_h^{m+1}|^2\,(2\boldsymbol{n}_h^m-\boldsymbol{n}_h^{m-1}),\boldsymbol{\omega}_h\right)_{\widetilde{\Gamma}^{m+1}}, \label{eq: full-n}\\
        &\left(\frac{3H_h^{m+1}-4H_h^m+H_h^{m-1}}{2\tau},\psi_h\right)_{\widetilde{\Gamma}^{m+1}} +\left(\nabla_{\widetilde{\Gamma}^{m+1}}H_h^{m+1},\nabla_{\widetilde{\Gamma}^{m+1}}\psi_h\right)_{\widetilde{\Gamma}^{m+1}}\nonumber\\
        &\qquad=\left(|\widetilde {\boldsymbol{A}}_h^{m+1}|^2\,(2H_h^m-H_h^{m-1}),\psi_h\right)_{\widetilde{\Gamma}^{m+1}}; \label{eq: full-H}\\
        \shortintertext{\textit{SAV approach:}}
        &\left(V_h^{m+1},\varphi_h\right)_{\widetilde{\Gamma}^{m+1}} =-\frac{r^{m+1}}{\sqrt{|\widetilde{\Gamma}^{m+1}|}}\left(H_h^{m+1},\varphi_h\right)_{\widetilde{\Gamma}^{m+1}}, \label{eq: full-V}\\
        &\frac{3r^{m+1}-4r^m+r^{m-1}}{2\tau}=\frac{1}{2\sqrt{|\widetilde{\Gamma}^{m+1}|}}
        \left(H_h^{m+1},V_h^{m+1}\right)_{\widetilde{\Gamma}^{m+1}}; \label{eq: full-r}\\
        \shortintertext{\textit{Surface update:}}
        &\boldsymbol{v}_h^{m+1}=I_h(V_h^{m+1}\boldsymbol{n}_h^{m+1}), \label{eq: full-v}\\
        &\left(\frac{\boldsymbol{X}^{m+1}-\boldsymbol{X}^m}{\tau},
        \boldsymbol{\eta}_h\right)_{\widetilde{\Gamma}^{m+1}}=\left(\frac{5\boldsymbol{v}_h^{m+1}+
        8\boldsymbol{v}_h^m-\boldsymbol{v}_h^{m-1}}{12},\boldsymbol{\eta}_h\right)_{\widetilde{\Gamma}^{m+1}}; \label{eq: full-x}
    \end{align}
\end{subequations}
where $\widetilde {\boldsymbol{A}}_h^{m+1}:=\nabla_{\widetilde{\Gamma}^{m+1}}(2\boldsymbol{n}_h^m-\boldsymbol{n}_h^{m-1})$. The full discretization \eqref{eq: full} is linear and can be solved sequentially: first the computation of geometric quantities \eqref{eq: full-n}--\eqref{eq: full-H} for $(\boldsymbol{n}_h^{m+1},H_h^{m+1})$, then the SAV approach \eqref{eq: full-V}--\eqref{eq: full-r} for $(V_h^{m+1},r^{m+1})$, and finally the surface update \eqref{eq: full-v}--\eqref{eq: full-x} for $\boldsymbol{v}_h^{m+1}$ and $\boldsymbol{X}^{m+1}$. 

Here we choose the starting values as follows. At $t_0$, we take
\begin{equation*}
    \boldsymbol{n}_h^0:=I_h\boldsymbol{n}(\cdot,0),\ \ H_h^0:=I_hH(\cdot,0),\ \ r^0:=\sqrt{|\Gamma_h^0|},\ \ \boldsymbol{v}_h^0:=-I_h(H_h^0\boldsymbol{n}_h^0),\ \ \boldsymbol{X}^0:=\mathrm{id}_{\Gamma_h^0}.
\end{equation*}
At $t_1$, they are assumed to be given, and can be computed by an implicit Runge--Kutta method \cite[Section~5]{KLL2019NM}.

\begin{prop}[Unique solvability]\label{prop: unique}
    If $\widetilde{\Gamma}^{m+1}$ is nondegenerate, then for any $\tau>0$ and $m\geq1$, the full discretization \eqref{eq: full} admits a unique solution.
\end{prop}
\begin{proof}
    As in \cite[Section~5]{KLL2019NM}, the linear systems \eqref{eq: full-n}, \eqref{eq: full-H} and \eqref{eq: full-x} for $\boldsymbol{n}_h^{m+1}$, $H_h^{m+1}$ and $\boldsymbol{X}^{m+1}$ have symmetric positive definite matrices. Taking $\varphi_h=H_h^{m+1}$ in \eqref{eq: full-V} and inserting it into \eqref{eq: full-r}, we get
    \begin{equation*}
        r^{m+1}=\frac{4r^m-r^{m-1}}{3+\tau\lVert H_h^{m+1}\rVert^2_{L^2(\widetilde{\Gamma}^{m+1})}/|\widetilde{\Gamma}^{m+1}|},
    \end{equation*}
    and then $V_h^{m+1}$ and $\boldsymbol{v}_h^{m+1}$ are uniquely determined by \eqref{eq: full-V} and \eqref{eq: full-v}, respectively.
\end{proof}

\begin{thm}[Unconditional energy stability]\label{thm: energy}
    Let $V_h^{m+1}$ and $r^{m+1}$ be given by the solution of \eqref{eq: full}. Then for any $\tau>0$ and $m\geq1$, it holds
    \begin{equation}\label{eq: energy decay, discrete I}
        \begin{aligned}
            &\left((r^{m+1})^2+(2r^{m+1}-r^m)^2\right)-\left((r^m)^2+(2r^m-r^{m-1})^2\right)\\
            &=-(r^{m+1}-2r^m+r^{m-1})^2-2\tau\lVert V_h^{m+1}\rVert^2_{L^2(\widetilde{\Gamma}^{m+1})}\leq0.
        \end{aligned}
    \end{equation}
\end{thm}
\begin{proof}
    Taking $\varphi_h=V_h^{m+1}$ in \eqref{eq: full-V} and multiplying \eqref{eq: full-r} by $4\tau r^{m+1}$, we obtain
    \begin{equation*}
        2\left(3r^{m+1}-4r^m+r^{m-1}\right)r^{m+1} =-2\tau\lVert V_h^{m+1}\rVert^2_{L^2(\widetilde{\Gamma}^{m+1})} .
    \end{equation*}
    Noticing the identity
    \begin{equation}\label{eq: bdf2-identity}
        \begin{aligned}
            2\left(3r^{m+1}-4r^m+r^{m-1}\right)r^{m+1} &=(r^{m+1})^2+(2r^{m+1}-r^m)^2-(r^m)^2\\
            &\quad-(2r^m-r^{m-1})^2+(r^{m+1}-2r^m+r^{m-1})^2 ,
        \end{aligned}
    \end{equation}
    we arrive at \eqref{eq: energy decay, discrete I}, which is the desired result.
\end{proof}
The proof only uses the SAV approach \eqref{eq: full-V}--\eqref{eq: full-r} and the identity \eqref{eq: bdf2-identity} of the A-stable BDF2 method for the scalar $r$. Thus the computation of geometric quantities and the surface update can be changed without losing the energy stability.

\begin{rem}\label{rem: tangential}
    The surface update can be changed to improve the mesh quality. In fact, the mean curvature flow only prescribes the normal velocity $V$, and any tangential velocity gives the same $\Gamma(t)$ \cite{DDE2005Acta,BGN2020Handbook}. Thus a tangential velocity can be added to the surface update $\boldsymbol{v}=V\boldsymbol{n}$ in \eqref{eq: mcf}, e.g., the MDR tangential velocity \cite{HuLi2022NM}
    \begin{equation}\label{eq: mdr}
        \Delta_{\Gamma}\boldsymbol{v}=\kappa\boldsymbol{n},\qquad \boldsymbol{v}\cdot\boldsymbol{n}=V,
    \end{equation}
    or the BGN tangential velocity \cite{BGN2007JCP,BGN2008JCP}
    \begin{equation}\label{eq: bgn}
        \Delta_{\Gamma}\boldsymbol{X}=\kappa\boldsymbol{n},\qquad \boldsymbol{v}\cdot\boldsymbol{n}=V,
    \end{equation}
    where $\kappa$ is an auxiliary variable. The evolution equations of $\boldsymbol{n}$ and $H$ in \eqref{eq: mcf} need to be changed accordingly \cite{HuLi2022NM}.
\end{rem}

\section{Optimal error bounds}\label{sec: error}

In this section, we establish the optimal error bounds of the full discretization \eqref{eq: full}.

\subsection{Main results}\label{sec: main}

We establish the convergence of \eqref{eq: full} under the following regularity assumption.
\begin{ass}\label{ass: reg}
    The geometric-SAV formulation \eqref{eq: sav} admits a smooth solution consisting of $V(\cdot,t):\Gamma(t)\to\mathbb{R}$, $r(t)=\sqrt{|\Gamma(t)|}$ and $(\boldsymbol{n},H,\boldsymbol{v})(\cdot,t):\Gamma(t)\to\mathbb{R}^3\times\mathbb{R}\times\mathbb{R}^3$ for $t\in[0,T]$, and $\boldsymbol{X}:\Gamma_0\times[0,T]\to\mathbb{R}^3$, with $\boldsymbol{X}(\cdot,t):\Gamma_0\to\Gamma(t)$ being a smooth diffeomorphism for $t\in[0,T]$.
\end{ass}

Let $\boldsymbol{X}_*(t):=I_h\boldsymbol{X}(\cdot,t)$ be the interpolation of the exact parameterization, $\Gamma_*(t):=\boldsymbol{X}_*(\Gamma_h^0,t)$, and denote $\boldsymbol{X}_*^m:=\boldsymbol{X}_*(t_m)$, $\Gamma_*^m:=\Gamma_*(t_m)$ and $\widetilde{\Gamma}_*^{m+1}:=\widetilde{\boldsymbol{X}}_*^{m+1}(\Gamma_h^0)$ with $\widetilde{\boldsymbol{X}}_*^{m+1}:=2\boldsymbol{X}_*^m-\boldsymbol{X}_*^{m-1}$.
Denote by $w_h^\ell$ the lift of $w_h\in\mathbb{K}(\Gamma_*(t))$ onto $\Gamma(t)$ \cite{Demlow2009}. For $w_h\in\mathbb{K}(\Gamma_h)$, its lift onto $\Gamma(t)$ is defined as $w_h^L:=\left(w_h\circ\boldsymbol{X}_h\circ\boldsymbol{X}_*(t)^{-1}\right)^\ell$ \cite[Section~3.4]{KLL2019NM}.

The following theorem shows that the geometric-SAV full discretization \eqref{eq: full} keeps the optimal-order convergence of \cite{KLL2019NM}.
\begin{thm}[Error estimate]\label{thm: error}
    Let Assumption~\ref{ass: reg} hold, $k\geq2$ and $\tau\leq C_0h$, and assume that the starting values satisfy, for $m=0,1$,
    \begin{equation}\label{eq: init-err}
        \begin{aligned}
            &|r^m-r(t_m)|+\|(\boldsymbol{n}_h^m)^L-\boldsymbol{n}(\cdot,t_m)\|_{H^1(\Gamma(t_m))}\\
            &\quad+\|(H_h^m)^L-H(\cdot,t_m)\|_{H^1(\Gamma(t_m))}+\|(\boldsymbol{v}_h^m)^L-\boldsymbol{v}(\cdot,t_m)\|_{H^1(\Gamma(t_m))}\\
            &\quad+\|(\boldsymbol{X}^m)^L-\mathrm{id}_{\Gamma(t_m)}\|_{H^1(\Gamma(t_m))}+\tau^{-1/2}\|\boldsymbol{X}^m-\boldsymbol{X}_*^m\|_{H^1(\Gamma_*^m)}\leq C\,(h^k+\tau^2).
        \end{aligned}
    \end{equation}
    Then there exists $h_0>0$ such that for $h\leq h_0$, the full discretization \eqref{eq: full} admits a unique solution, and for $2\leq m\leq T/\tau$, it holds
    \begin{equation}\label{eq: err-bound}
        \begin{aligned}
            &\|(V_h^m)^L-V(\cdot,t_m)\|_{H^1(\Gamma(t_m))}+|r^m-r(t_m)|+\|(\boldsymbol{n}_h^m)^L-\boldsymbol{n}(\cdot,t_m)\|_{H^1(\Gamma(t_m))}\\
            &\quad+\|(H_h^m)^L-H(\cdot,t_m)\|_{H^1(\Gamma(t_m))}+\|(\boldsymbol{v}_h^m)^L-\boldsymbol{v}(\cdot,t_m)\|_{H^1(\Gamma(t_m))}\\
            &\quad+\|(\boldsymbol{X}^m)^L-\mathrm{id}_{\Gamma(t_m)}\|_{H^1(\Gamma(t_m))}\leq C\,(h^k+\tau^2),
        \end{aligned}
    \end{equation}
    where $C$ is independent of $h$, $\tau$ and $m$.
\end{thm}

The computation of geometric quantities \eqref{eq: full-n}--\eqref{eq: full-H} and the surface update \eqref{eq: full-v}--\eqref{eq: full-x} are the same as in \cite{KLL2026LM}, and their estimates follow. Thus, to prove Theorem~\ref{thm: error}, we only need to show the estimates of $V$ and $r$ from the SAV approach \eqref{eq: full-V}--\eqref{eq: full-r}.

The key ingredients for the estimates of $V$ and $r$ are the geometric-SAV consistency $r^2=|\Gamma(t)|$ and the geometric-SAV energy estimate $\frac{\mathrm{d}}{\mathrm{d}t} r^2=-\lVert V\rVert^2_{L^2(\Gamma(t))}$ of \eqref{eq: sav}. If both hold at the discrete level, the former gives $V\approx-H$, which reduces the estimate of $V$ to that of $H$, and the latter reduces the estimate of $r$ to that of $V$.

\subsection{Preliminaries}\label{sec: prelim}

Let $\boldsymbol{v}_*^m:=I_h\boldsymbol{v}(\cdot,t_m)$, $\boldsymbol{n}_*^m\in [\mathbb{K}(\Gamma_*^m)]^3$ and $H_*^m\in \mathbb{K}(\Gamma_*^m)$ be the Ritz projections of $\boldsymbol{n}(\cdot,t_m)$ and $H(\cdot,t_m)$ \cite[(6.2)]{KLL2026LM}, $r_*^m:=r(t_m)=\sqrt{|\Gamma(t_m)|}$, and $V_*^m:=-\frac{r_*^m}{\sqrt{|\widetilde{\Gamma}_*^m|}}H_*^m$ for $m\geq2$. We recall the following results.
\begin{lem}\label{lem: aux}
    Under Assumption~\ref{ass: reg}, there exists $h_0>0$ such that for $h\leq h_0$, $t\in[0,T]$ and $0\leq m\leq T/\tau$, the following hold:
    \begin{enumerate}
        \item[(i)] For $u_h,w_h\in \mathbb{K}(\Gamma_*(t))$ and $j=0,1$ \cite[Lemmas~5.1 and~5.6]{Kovacs2018IMA},
        \begin{align*}
            &C^{-1}\|u_h\|_{H^j(\Gamma_*(t))}\leq\|u_h^\ell\|_{H^j(\Gamma(t))} \leq C\|u_h\|_{H^j(\Gamma_*(t))},\\
            &\left|\left(u_h,w_h\right)_{\Gamma_*(t)}-\left(u_h^\ell,w_h^\ell\right)_{\Gamma(t)}\right| \leq Ch^{k+1}\|u_h\|_{L^2(\Gamma_*(t))}\|w_h\|_{L^2(\Gamma_*(t))}.
        \end{align*}
        \item[(ii)] Let $\Gamma_{\boldsymbol Y}:=\boldsymbol Y(\Gamma_h^0)$ and $\Gamma_{\boldsymbol Z}:=\boldsymbol Z(\Gamma_h^0)$ with $\boldsymbol Y,\boldsymbol Z\in[\mathbb{K}(\Gamma_h^0)]^3$ satisfying $\|\boldsymbol Y-\boldsymbol{X}_*(t)\|_{W^{1,\infty}(\Gamma_*(t))}\leq\frac14$ and $\|\boldsymbol Z-\boldsymbol{X}_*(t)\|_{W^{1,\infty}(\Gamma_*(t))}\leq\frac14$, and let $\boldsymbol{e}_h:=\boldsymbol Y-\boldsymbol Z$. Then for $u_h,w_h\in \mathbb{K}(\Gamma_*(t))$, $1\leq p\leq\infty$ and $j=0,1$ \cite[Lemmas~7.1--7.2]{KLL2019NM},
        \begin{align*}
            &C^{-1}\|u_h\|_{W^{j,p}(\Gamma_*(t))}\leq\|u_h\|_{W^{j,p}(\Gamma_{\boldsymbol Y})} \leq C\|u_h\|_{W^{j,p}(\Gamma_*(t))},\\
            &\left|\left(u_h,w_h\right)_{\Gamma_{\boldsymbol Y}}-\left(u_h,w_h\right)_{\Gamma_{\boldsymbol Z}}\right| \leq C\|u_h\|_{L^\infty(\Gamma_*(t))}\|w_h\|_{L^2(\Gamma_*(t))} \|\boldsymbol{e}_h\|_{H^1(\Gamma_*(t))},\\
            &\left|\left(u_h,w_h\right)_{\Gamma_{\boldsymbol Y}}-\left(u_h,w_h\right)_{\Gamma_{\boldsymbol Z}}\right| \leq C\|u_h\|_{L^2(\Gamma_*(t))}\|w_h\|_{L^2(\Gamma_*(t))} \|\boldsymbol{e}_h\|_{W^{1,\infty}(\Gamma_*(t))}.
        \end{align*}
        \item[(iii)] The Ritz projection $H_*^m$ satisfies \cite[(6.3)]{KLL2026LM}, \cite[Section~7.3]{KLL2019NM}
        \begin{align*}
            &\|(H_*^m)^\ell-H(\cdot,t_m)\|_{L^2(\Gamma(t_m))} +h\,\|(H_*^m)^\ell-H(\cdot,t_m)\|_{H^1(\Gamma(t_m))}\leq Ch^{k+1},\\
            &\|H_*^m\|_{W^{1,\infty}(\Gamma_*^m)}\leq C,
        \end{align*}
        and the same holds for $\boldsymbol{n}_*^m$.
        \item[(iv)] For $u_h,w_h\in \mathbb{K}(\Gamma_*(t))$, the Lagrange interpolation satisfies \cite[Lemma~5.3]{KLL2021Willmore}
        \begin{equation*}
            \|I_h(u_hw_h)\|_{H^1(\Gamma_*(t))} \leq C\|u_h\|_{H^1(\Gamma_*(t))}\|w_h\|_{W^{1,\infty}(\Gamma_*(t))}.
        \end{equation*}
    \end{enumerate}
\end{lem}

\subsection{Consistency}\label{sec: consistency}

Inserting $\boldsymbol{v}_*^m, \boldsymbol{n}_*^m, H_*^m, r_*^m, V_*^m$ into \eqref{eq: full-V}--\eqref{eq: full-r} and \eqref{eq: full-v}, we obtain, for all $\varphi_h\in\mathbb{K}(\widetilde{\Gamma}_*^{m+1})$,
\begin{subequations}\label{eq: defects}
    \begin{align}
        &\left(V_*^{m+1},\varphi_h\right)_{\widetilde{\Gamma}_*^{m+1}} =-\frac{r_*^{m+1}}{\sqrt{|\widetilde{\Gamma}_*^{m+1}|}}\left(H_*^{m+1},\varphi_h\right)_{\widetilde{\Gamma}_*^{m+1}}, \label{eq: defect-V}\\
        &\frac{3r_*^{m+1}-4r_*^m+r_*^{m-1}}{2\tau}=\frac{1}{2\sqrt{|\widetilde{\Gamma}_*^{m+1}|}}\left(H_*^{m+1},V_*^{m+1}\right)_{\widetilde{\Gamma}_*^{m+1}}+d_r^{m+1}, \label{eq: defect-r}\\
        &\boldsymbol{v}_*^{m+1}=I_h(V_*^{m+1}\boldsymbol{n}_*^{m+1})+\boldsymbol{d}_{\boldsymbol{v}}^{m+1}, \label{eq: defect-v}
    \end{align}
\end{subequations}
where $d_r^{m+1}$ and $\boldsymbol{d}_{\boldsymbol{v}}^{m+1}$ are the defects.

\begin{lem}[Defect bounds]\label{lem: defects}
    Under Assumption~\ref{ass: reg}, there exist $h_0>0$ and $\tau_0>0$ such that for $h\leq h_0$, $\tau\leq\tau_0$ and $1\leq m\leq T/\tau-1$, it holds
    \begin{equation}\label{eq: defect-bounds}
        |d_r^{m+1}|+\|\boldsymbol{d}_{\boldsymbol{v}}^{m+1}\|_{H^1(\Gamma_*^{m+1})}\leq C\,(h^k+\tau^2).
    \end{equation}
\end{lem}
\begin{proof}
    We first show the geometric-SAV consistency between the SAV energy $(r_*^{m+1})^2 = |\Gamma(t_{m+1})|$ and the geometric energy $|\widetilde{\Gamma}_*^{m+1}|$. By the Taylor expansion, $\|\widetilde{\boldsymbol{X}}_*^{m+1}-\boldsymbol{X}_*^{m+1}\|_{W^{1,\infty}(\Gamma_*^{m+1})}\leq C\tau^2\leq\frac14$ for $\tau\leq\tau_0$. Thus Lemma~\ref{lem: aux}(i)--(ii) with $u_h=w_h=1$ give
    \begin{equation}\label{eq: Estar}
        \begin{aligned}
            \left||\widetilde{\Gamma}_*^{m+1}|-|\Gamma(t_{m+1})|\right|&\leq\left||\Gamma_*^{m+1}|-|\Gamma(t_{m+1})|\right|+\left||\widetilde{\Gamma}_*^{m+1}|-|\Gamma_*^{m+1}|\right|\\
            &\leq C(h^{k+1}+\tau^2),
        \end{aligned}
    \end{equation}
    and thus $|\widetilde{\Gamma}_*^{m+1}|\geq C>0$ and
    \begin{equation}\label{eq: ratio-star}
        \left|\frac{r_*^{m+1}}{\sqrt{|\widetilde{\Gamma}_*^{m+1}|}} - 1\right| =\frac{\left||\widetilde{\Gamma}_*^{m+1}|-|\Gamma(t_{m+1})|\right|}{\sqrt{|\widetilde{\Gamma}_*^{m+1}|}\,\left(\sqrt{|\widetilde{\Gamma}_*^{m+1}|}+\sqrt{|\Gamma(t_{m+1})|}\right)} \leq C(h^{k+1}+\tau^2).
    \end{equation}
    By \eqref{eq: defect-V}, we have $V_*^{m+1}+H_*^{m+1}=-\left(\frac{r_*^{m+1}}{\sqrt{|\widetilde{\Gamma}_*^{m+1}|}}-1\right)H_*^{m+1}$, which together with \eqref{eq: ratio-star} and Lemma~\ref{lem: aux}(iii) gives
    \begin{equation}\label{eq: Vstar}
        \|V_*^{m+1}+H_*^{m+1}\|_{W^{1,\infty}(\Gamma_*^{m+1})}\leq C(h^{k+1}+\tau^2).
    \end{equation}
    Let $\hat{\boldsymbol{d}}_{\boldsymbol{v}}^{m+1}$ be the defect given by $\boldsymbol{v}_*^{m+1}=-I_h(H_*^{m+1}\boldsymbol{n}_*^{m+1})+\hat{\boldsymbol{d}}_{\boldsymbol{v}}^{m+1}$. By \cite[(6.6)]{KLL2026LM}, we know that $\|\hat{\boldsymbol{d}}_{\boldsymbol{v}}^{m+1}\|_{H^1(\Gamma_*^{m+1})}\leq C(h^k+\tau^2)$. By \eqref{eq: defect-v}, we further have
    \begin{equation*}
        \boldsymbol{d}_{\boldsymbol{v}}^{m+1}=\hat {\boldsymbol{d}}_{\boldsymbol{v}}^{m+1}-I_h\left((V_*^{m+1}+H_*^{m+1})\boldsymbol{n}_*^{m+1}\right),
    \end{equation*}
    and thus \eqref{eq: Vstar} and Lemma~\ref{lem: aux}(iv) give $\|\boldsymbol{d}_{\boldsymbol{v}}^{m+1}\|_{H^1(\Gamma_*^{m+1})}\leq C(h^k+\tau^2)$.

    Then we estimate $d_r^{m+1}$ by the geometric-SAV energy estimate. Taking $\varphi_h=V_*^{m+1}$ in \eqref{eq: defect-V}, multiplying \eqref{eq: defect-r} by $2r_*^{m+1}$, and subtracting \eqref{eq: energy} at $t_{m+1}$, we obtain
    \begin{equation*}
        \begin{aligned}
            2r_*^{m+1}d_r^{m+1}&=2r_*^{m+1}\left(\frac{3r_*^{m+1}-4r_*^m+r_*^{m-1}}{2\tau}-\frac{\mathrm{d}}{\mathrm{d}t} r(t_{m+1})\right)\\
            &\quad+\left(\lVert V_*^{m+1}\rVert^2_{L^2(\widetilde{\Gamma}_*^{m+1})}-\lVert V(\cdot,t_{m+1})\rVert^2_{L^2(\Gamma(t_{m+1}))}\right).
        \end{aligned}
    \end{equation*}
    The first term is bounded by $C\tau^2$ by the Taylor expansion. For the second term, noticing $V=-H$, we have
    \begin{equation*}
        \begin{aligned}
            &\left|\lVert V_*^{m+1}\rVert^2_{L^2(\widetilde{\Gamma}_*^{m+1})}-\lVert V(\cdot,t_{m+1})\rVert^2_{L^2(\Gamma(t_{m+1}))}\right|\\
            &\leq\left|\lVert V_*^{m+1}\rVert^2_{L^2(\widetilde{\Gamma}_*^{m+1})}-\lVert H_*^{m+1}\rVert^2_{L^2(\widetilde{\Gamma}_*^{m+1})}\right|\\
            &\quad+\left|\lVert H_*^{m+1}\rVert^2_{L^2(\widetilde{\Gamma}_*^{m+1})}-\lVert H(\cdot,t_{m+1})\rVert^2_{L^2(\Gamma(t_{m+1}))}\right|\\
            &\leq C(h^{k+1}+\tau^2).
        \end{aligned}
    \end{equation*}
    Here the first term is bounded by \eqref{eq: Vstar}, and the second term is bounded similarly to \eqref{eq: Estar} by Lemma~\ref{lem: aux}(i)--(iii) with $u_h=w_h=H_*^{m+1}$. Since $r_*^{m+1}=\sqrt{|\Gamma(t_{m+1})|}\geq C>0$, we get $|d_r^{m+1}|\leq C(h^{k+1}+\tau^2)$.
\end{proof}

\subsection{Stability}\label{sec: stability}

We define the errors
\begin{equation*}
    \begin{aligned}
        &e_V^m:=V_h^m-V_*^m,\quad e_r^m:=r^m-r_*^m,\quad \boldsymbol{e}_{\boldsymbol{n}}^m:=\boldsymbol{n}_h^m-\boldsymbol{n}_*^m,\quad e_H^m:=H_h^m-H_*^m,\\
        &\boldsymbol{e}_{\boldsymbol{v}}^m:=\boldsymbol{v}_h^m-\boldsymbol{v}_*^m,\quad \boldsymbol{e}_{\boldsymbol{X}}^m:=\boldsymbol{X}^m-\boldsymbol{X}_*^m,\quad \widetilde {\boldsymbol{e}}_{\boldsymbol{X}}^{m+1}:=2\boldsymbol{e}_{\boldsymbol{X}}^m-\boldsymbol{e}_{\boldsymbol{X}}^{m-1}.
    \end{aligned}
\end{equation*}
As in \cite[Section~6.3]{KLL2026LM}, we use an induction argument. The induction assumption is that, for some $1\leq M\leq T/\tau-1$ and all $0\leq m\leq M$,
\begin{equation}\label{eq: induction}
    \|\boldsymbol{e}_{\boldsymbol{n}}^m\|_{H^1(\Gamma_*^m)}+\|e_H^m\|_{H^1(\Gamma_*^m)}+\|\boldsymbol{e}_{\boldsymbol{v}}^m\|_{H^1(\Gamma_*^m)}+\|\boldsymbol{e}_{\boldsymbol{X}}^m\|_{H^1(\Gamma_*^m)}\leq h^{3/2}.
\end{equation}
It holds for $M=1$ by \eqref{eq: init-err}, Lemma~\ref{lem: aux}(iii), $k\geq2$ and $\tau\leq C_0h$ for small $h$. By the induction assumption \eqref{eq: induction} and the inverse estimate $\|w_h\|_{W^{1,\infty}(\Gamma_*^m)}\leq Ch^{-1}\|w_h\|_{H^1(\Gamma_*^m)}$, Lemma~\ref{lem: aux}(ii) applies to the surfaces $\widetilde{\Gamma}^{m+1}$, $\widetilde{\Gamma}_*^{m+1}$, $\Gamma_*^{m+1}$, $\Gamma_*^m$ and $\Gamma_*^{m-1}$ for $1\leq m\leq M$ and small $h$. Thus $\widetilde{\Gamma}^{m+1}$ is nondegenerate, and \eqref{eq: full} admits a unique solution at $t_{m+1}$ by Proposition~\ref{prop: unique}.

Since $(\boldsymbol{n}_h^{m+1},H_h^{m+1})$ is solved first in \eqref{eq: full}, the estimate \cite[(6.10)]{KLL2026LM} bounds $\boldsymbol{e}_{\boldsymbol{n}}^{m+1}$ and $e_H^{m+1}$ only by the errors at the previous time levels and the defects. Thus \eqref{eq: induction} gives $\|\boldsymbol{e}_{\boldsymbol{n}}^{m+1}\|_{H^1(\Gamma_*^{m+1})}+\|e_H^{m+1}\|_{H^1(\Gamma_*^{m+1})}\leq Ch^{3/2}$ for $1\leq m\leq M$, and by the inverse estimate and Lemma~\ref{lem: aux}(iii), we have
\begin{equation}\label{eq: bdd}
    \|\boldsymbol{n}_h^m\|_{W^{1,\infty}(\Gamma_*^m)}+\|H_h^m\|_{W^{1,\infty}(\Gamma_*^m)}\leq C\qquad\text{for }0\leq m\leq M+1.
\end{equation}

\begin{lem}[Stability]\label{lem: stability}
    Under the assumptions of Theorem~\ref{thm: error} and the induction assumption \eqref{eq: induction}, for $1\leq m\leq M$, it holds
    \begin{align}
        &\|e_V^{m+1}\|_{H^1(\Gamma_*^{m+1})}\leq C\left(|e_r^{m+1}|+\|e_H^{m+1}\|_{H^1(\Gamma_*^{m+1})}\right)\nonumber\\
        &\qquad\qquad+C\left(\|\boldsymbol{e}_{\boldsymbol{X}}^m\|_{H^1(\Gamma_*^m)}+\|\boldsymbol{e}_{\boldsymbol{X}}^{m-1}\|_{H^1(\Gamma_*^{m-1})}+h^{k+1}+\tau^2\right), \label{eq: eV-bound}\\
        &(e_r^{m+1})^2+(2e_r^{m+1}-e_r^m)^2+\tau\|e_V^{m+1}\|^2_{L^2(\widetilde{\Gamma}^{m+1})}\nonumber\\
        &\leq(e_r^m)^2+(2e_r^m-e_r^{m-1})^2+C\tau\left(|e_r^{m+1}|^2+|d_r^{m+1}|^2\right)\nonumber\\
        &\qquad+C\tau\left(\|e_H^{m+1}\|^2_{L^2(\Gamma_*^{m+1})}+\|\boldsymbol{e}_{\boldsymbol{X}}^m\|^2_{H^1(\Gamma_*^m)}+\|\boldsymbol{e}_{\boldsymbol{X}}^{m-1}\|^2_{H^1(\Gamma_*^{m-1})}\right). \label{eq: r-step}
    \end{align}
\end{lem}
\begin{proof}
    Subtracting \eqref{eq: defect-V}--\eqref{eq: defect-r} from \eqref{eq: full-V}--\eqref{eq: full-r}, we obtain the error equations
    \begin{subequations}\label{eq: err}
        \begin{align}
            &e_V^{m+1}=-\frac{r^{m+1}}{\sqrt{|\widetilde{\Gamma}^{m+1}|}}\,H_h^{m+1}+\frac{r_*^{m+1}}{\sqrt{|\widetilde{\Gamma}_*^{m+1}|}}\,H_*^{m+1}, \label{eq: err-V}\\
            &\frac{3e_r^{m+1}-4e_r^m+e_r^{m-1}}{2\tau}=\frac{\left(H_h^{m+1},V_h^{m+1}\right)_{\widetilde{\Gamma}^{m+1}}}{2\sqrt{|\widetilde{\Gamma}^{m+1}|}} -\frac{\left(H_*^{m+1},V_*^{m+1}\right)_{\widetilde{\Gamma}_*^{m+1}}}{2\sqrt{|\widetilde{\Gamma}_*^{m+1}|}}\nonumber\\
            &\qquad\qquad\qquad\qquad\qquad\quad-d_r^{m+1}. \label{eq: err-r}
        \end{align}
    \end{subequations}
    By Lemma~\ref{lem: aux}(ii) and the induction assumption \eqref{eq: induction}, we have
    \begin{equation}\label{eq: tilde-eX}
        \|\widetilde {\boldsymbol{e}}_{\boldsymbol{X}}^{m+1}\|_{H^1(\Gamma_*^{m+1})}\leq C\left(\|\boldsymbol{e}_{\boldsymbol{X}}^m\|_{H^1(\Gamma_*^m)}+\|\boldsymbol{e}_{\boldsymbol{X}}^{m-1}\|_{H^1(\Gamma_*^{m-1})}\right)\leq Ch^{3/2}.
    \end{equation}

    We first show the geometric-SAV consistency between the SAV energy $(r^{m+1})^2$ and the geometric energy $|\widetilde{\Gamma}^{m+1}|$. Lemma~\ref{lem: aux}(ii) with $u_h=w_h=1$ gives
    \begin{equation}\label{eq: area-err}
        \left||\widetilde{\Gamma}^{m+1}|-|\widetilde{\Gamma}_*^{m+1}|\right|\leq C\,\|\widetilde {\boldsymbol{e}}_{\boldsymbol{X}}^{m+1}\|_{H^1(\Gamma_*^{m+1})},
    \end{equation}
    and thus $|\widetilde{\Gamma}^{m+1}|\geq C>0$ for small $h$ by \eqref{eq: Estar} and \eqref{eq: tilde-eX}. Similar to \eqref{eq: ratio-star}, by \eqref{eq: Estar} and \eqref{eq: area-err}, we obtain
    \begin{equation}\label{eq: ratio-h}
        \left|\frac{r^{m+1}}{\sqrt{|\widetilde{\Gamma}^{m+1}|}}-1\right|\leq C\left(|e_r^{m+1}|+\|\widetilde {\boldsymbol{e}}_{\boldsymbol{X}}^{m+1}\|_{H^1(\Gamma_*^{m+1})}+h^{k+1}+\tau^2\right).
    \end{equation}
    By \eqref{eq: err-V}, we have
    \begin{equation*}
        e_V^{m+1}=-\left(\frac{r^{m+1}}{\sqrt{|\widetilde{\Gamma}^{m+1}|}}-1\right)H_h^{m+1}+\left(\frac{r_*^{m+1}}{\sqrt{|\widetilde{\Gamma}_*^{m+1}|}}-1\right)H_*^{m+1}-e_H^{m+1},
    \end{equation*}
    which together with \eqref{eq: ratio-h}, \eqref{eq: ratio-star}, \eqref{eq: bdd}, Lemma~\ref{lem: aux}(iii) and \eqref{eq: tilde-eX} gives \eqref{eq: eV-bound}.

    Then we estimate $e_r^{m+1}$ by the geometric-SAV energy estimate. Multiplying \eqref{eq: err-r} by $4\tau e_r^{m+1}$, taking the inner product of \eqref{eq: err-V} with $2\tau e_V^{m+1}$ over $\widetilde{\Gamma}^{m+1}$, and using \eqref{eq: bdf2-identity}, $H_h^{m+1}=H_*^{m+1}+e_H^{m+1}$ and $V_h^{m+1}=V_*^{m+1}+e_V^{m+1}$, we obtain
    \begin{equation*}
        \begin{aligned}
            &\left((e_r^{m+1})^2+(2e_r^{m+1}-e_r^m)^2\right)-\left((e_r^m)^2+(2e_r^m-e_r^{m-1})^2\right)\\
            &\quad+(e_r^{m+1}-2e_r^m+e_r^{m-1})^2 + 2\tau\|e_V^{m+1}\|^2_{L^2(\widetilde{\Gamma}^{m+1})}\\
            &=2\tau e_r^{m+1}\left(\frac{\left(H_*^{m+1},V_*^{m+1}\right)_{\widetilde{\Gamma}^{m+1}}}{\sqrt{|\widetilde{\Gamma}^{m+1}|}} -\frac{\left(H_*^{m+1},V_*^{m+1}\right)_{\widetilde{\Gamma}_*^{m+1}}}{\sqrt{|\widetilde{\Gamma}_*^{m+1}|}}\right)\\
            &\quad+\frac{2\tau e_r^{m+1}}{\sqrt{|\widetilde{\Gamma}^{m+1}|}}\left(e_H^{m+1},V_*^{m+1}\right)_{\widetilde{\Gamma}^{m+1}}\\
            &\quad-2\tau r_*^{m+1}\left(\frac{1}{\sqrt{|\widetilde{\Gamma}^{m+1}|}} -\frac{1}{\sqrt{|\widetilde{\Gamma}_*^{m+1}|}}\right)\left(H_*^{m+1},e_V^{m+1}\right)_{\widetilde{\Gamma}^{m+1}}\\
            &\quad-\frac{2\tau r_*^{m+1}}{\sqrt{|\widetilde{\Gamma}^{m+1}|}}\left(e_H^{m+1}, e_V^{m+1}\right)_{\widetilde{\Gamma}^{m+1}}-4\tau e_r^{m+1} d_r^{m+1}\\
            &:=J_1+J_2+J_3+J_4+J_5.
        \end{aligned}
    \end{equation*}
    Noticing that $|\widetilde{\Gamma}^{m+1}|,|\widetilde{\Gamma}_*^{m+1}|\geq C>0$, we have
    \begin{equation*}
        \begin{aligned}
            |J_1|&\leq\frac{2\tau|e_r^{m+1}|}{\sqrt{|\widetilde{\Gamma}^{m+1}|}}\left|\left(H_*^{m+1},V_*^{m+1}\right)_{\widetilde{\Gamma}^{m+1}}-\left(H_*^{m+1},V_*^{m+1}\right)_{\widetilde{\Gamma}_*^{m+1}}\right|\\
            &\quad+2\tau|e_r^{m+1}|\left|\frac{1}{\sqrt{|\widetilde{\Gamma}^{m+1}|}}-\frac{1}{\sqrt{|\widetilde{\Gamma}_*^{m+1}|}}\right|\left|\left(H_*^{m+1},V_*^{m+1}\right)_{\widetilde{\Gamma}_*^{m+1}}\right|\\
            &\leq C\tau|e_r^{m+1}| \|\widetilde {\boldsymbol{e}}_{\boldsymbol{X}}^{m+1}\|_{H^1(\Gamma_*^{m+1})},
        \end{aligned}
    \end{equation*}
    where the first term is bounded by Lemma~\ref{lem: aux}(ii) with $\boldsymbol{e}_h=\widetilde{\boldsymbol{e}}_{\boldsymbol{X}}^{m+1}$, and the second term by \eqref{eq: area-err}. The other terms are bounded similarly:
    \begin{align*}
        |J_2|&\leq C\tau|e_r^{m+1}|\|e_H^{m+1}\|_{L^2(\Gamma_*^{m+1})},\\
        |J_3|&\leq C\tau\|e_V^{m+1}\|_{L^2(\widetilde{\Gamma}^{m+1})} \|\widetilde {\boldsymbol{e}}_{\boldsymbol{X}}^{m+1}\|_{H^1(\Gamma_*^{m+1})},\\
        |J_4|&\leq C\tau\|e_H^{m+1}\|_{L^2(\Gamma_*^{m+1})}\|e_V^{m+1}\|_{L^2(\widetilde{\Gamma}^{m+1})}, \\
        |J_5|& \leq 4\tau |e_r^{m+1}|\,|d_r^{m+1}|.
    \end{align*}
    Using Young's inequality to absorb $e_V^{m+1}$ in $J_3$ and $J_4$ into $2\tau\|e_V^{m+1}\|^2_{L^2(\widetilde{\Gamma}^{m+1})}$, dropping $(e_r^{m+1}-2e_r^m+e_r^{m-1})^2$, and using \eqref{eq: tilde-eX}, we obtain \eqref{eq: r-step}.
\end{proof}

\subsection{Proof of Theorem~\ref{thm: error}}\label{sec: proof-thm}

Let
\begin{equation*}
    \mathcal{E}^m:=|e_r^m|^2+\|\boldsymbol{e}_{\boldsymbol{n}}^m\|^2_{H^1(\Gamma_*^m)}+\|e_H^m\|^2_{H^1(\Gamma_*^m)}+\|\boldsymbol{e}_{\boldsymbol{X}}^m\|^2_{H^1(\Gamma_*^m)},
\end{equation*}
which satisfies $\mathcal{E}^0+\mathcal{E}^1\leq C(h^k+\tau^2)^2$ by \eqref{eq: init-err}. For $2\leq m\leq M+1$, noticing $\boldsymbol{e}_{\boldsymbol{v}}^m=I_h\left(e_V^m\boldsymbol{n}_h^m+V_*^m\boldsymbol{e}_{\boldsymbol{n}}^m\right)-\boldsymbol{d}_{\boldsymbol{v}}^m$, \eqref{eq: bdd}, \eqref{eq: eV-bound} and Lemma~\ref{lem: defects} give
\begin{equation}\label{eq: velocity}
    \|e_V^m\|^2_{H^1(\Gamma_*^m)}+\|\boldsymbol{e}_{\boldsymbol{v}}^m\|^2_{H^1(\Gamma_*^m)}\leq C\left(\mathcal{E}^m+\mathcal{E}^{m-1}+\mathcal{E}^{m-2}\right)+C\,(h^k+\tau^2)^2.
\end{equation}
Summing \eqref{eq: r-step} with Lemma~\ref{lem: defects}, and applying \cite[(6.10) and (6.17)]{KLL2026LM} with $\lambda^m=0$ and \cite[(6.6)]{KLL2026LM} to $\boldsymbol{n}$, $H$ and $\boldsymbol{X}$, we obtain
\begin{align}
    &|e_r^m|^2+\tau\sum_{j=2}^m\|e_V^j\|^2_{L^2(\widetilde{\Gamma}^j)}\leq C\tau\sum_{j=2}^m \mathcal{E}^j+C\,(h^k+\tau^2)^2, \label{eq: er-sum}\\
    &\|\boldsymbol{e}_{\boldsymbol{n}}^m\|^2_{H^1(\Gamma_*^m)}+\|e_H^m\|^2_{H^1(\Gamma_*^m)}+\|\boldsymbol{e}_{\boldsymbol{X}}^m\|^2_{H^1(\Gamma_*^m)}\nonumber\\
    &\qquad\leq C\tau\sum_{j=2}^m\left(\mathcal{E}^j+\|\boldsymbol{e}_{\boldsymbol{v}}^j\|^2_{H^1(\Gamma_*^j)}\right)+C\,(h^k+\tau^2)^2. \label{eq: stab-geo}
\end{align}
Inserting \eqref{eq: velocity} into \eqref{eq: stab-geo} and adding \eqref{eq: er-sum}, we get
\begin{equation}\label{eq: pre-gronwall}
    \mathcal{E}^m\leq C\tau\sum_{j=2}^{m}\mathcal{E}^j+C\,(h^k+\tau^2)^2,
\end{equation}
and thus $\mathcal{E}^m\leq C(h^k+\tau^2)^2$ for small $\tau$ by the discrete Gronwall inequality. Together with \eqref{eq: velocity}, this gives, for $2\leq m\leq M+1$,
\begin{equation}\label{eq: H1-bound}
    \begin{aligned}
        &\|e_V^m\|_{H^1(\Gamma_*^m)}+|e_r^m|+\|\boldsymbol{e}_{\boldsymbol{n}}^m\|_{H^1(\Gamma_*^m)}+\|e_H^m\|_{H^1(\Gamma_*^m)}\\
        &\quad+\|\boldsymbol{e}_{\boldsymbol{v}}^m\|_{H^1(\Gamma_*^m)}+\|\boldsymbol{e}_{\boldsymbol{X}}^m\|_{H^1(\Gamma_*^m)} \leq C\,(h^k+\tau^2),
    \end{aligned}
\end{equation}
where $C$ is independent of $M$.

Next we show that the induction assumption \eqref{eq: induction} also holds for $m=M+1$. By \eqref{eq: H1-bound}, $k\geq2$ and $\tau\leq C_0h$, the left-hand side of \eqref{eq: induction} with $m=M+1$ is bounded by $C(h^k+\tau^2)\leq Ch^2\leq h^{3/2}$ for small $h$, which completes the induction. Thus \eqref{eq: H1-bound} holds for $2\leq m\leq T/\tau$.

Finally, by Lemma~\ref{lem: aux}(i) and (iii), \eqref{eq: Vstar}, $V=-H$ and the interpolation error \cite[Section~2.5]{Demlow2009}, \eqref{eq: H1-bound} gives \eqref{eq: err-bound}, which completes the proof of Theorem~\ref{thm: error}.\hfill$\square$

\section{Extension to other geometric flows}\label{sec: ext}

The geometric-SAV approach provides a general framework to establish the energy stability of full discretizations for geometric flows. Let $W(\Gamma)>0$ be the energy and $\mu:=\frac{\delta W(\Gamma)}{\delta\Gamma}$ be its first variation. By introducing $r(t):=\sqrt{W(\Gamma(t))}$, the $L^2$-gradient flow $V=-\mu$ is reformulated as
\begin{equation}\label{eq: ext-sav}
    V=-\frac{r}{\sqrt{W(\Gamma(t))}}\,\mu,\qquad \frac{\mathrm{d}}{\mathrm{d}t} r=\frac{1}{2\sqrt{W(\Gamma(t))}}\int_{\Gamma(t)}\mu V.
\end{equation}
In this section, we take the anisotropic mean curvature flow and surface diffusion as examples to show how to design the geometric-SAV approach for other geometric flows. The extension to the Willmore flow and the Gauss curvature flow is also straightforward.

\subsection{For anisotropic mean curvature flow}\label{sec: ext-aniso}

The anisotropic mean curvature flow $V=-\mu$ is the $L^2$-gradient flow of the anisotropic surface energy $W(\Gamma)=\int_\Gamma\gamma(\boldsymbol{n})$, where the first variation $\mu$ is also called the chemical potential \cite{BGN2008NManiso,DGK2025}. By the Cahn--Hoffman vector $\boldsymbol\xi:=\nabla\gamma(\boldsymbol{n})$, $\mu$ is given as \cite{JiangZhao2019,ZhaoJiangBao2020SISC}
\begin{equation}\label{eq: aniso-geo}
    \mu=\boldsymbol{H}_\gamma\cdot\boldsymbol{n},\qquad \boldsymbol{H}_\gamma=-\nabla_{\Gamma}\cdot\left(\left(\gamma(\boldsymbol{n})I_3-\boldsymbol{n}\boldsymbol\xi^T\right)\nabla_{\Gamma}\boldsymbol{X}\right).
\end{equation}
However, it is difficult to prove the energy stability of the full discretizations based on \eqref{eq: aniso-geo} \cite{JiangZhao2019,ZhaoJiangBao2020SISC}.

Using the geometric equations \eqref{eq: aniso-geo}, the SAV approach \eqref{eq: ext-sav} and the surface update by the MDR tangential velocity \eqref{eq: mdr}, we obtain the geometric-SAV formulation of the anisotropic mean curvature flow: Given $\Gamma_0$, $r(0)=\sqrt{W(\Gamma_0)}$ and $\boldsymbol{X}(\cdot,0)=\mathrm{id}_{\Gamma_0}$, for $t>0$, find $\boldsymbol{H}_\gamma(\cdot,t)$, $\mu(\cdot,t)$, $V(\cdot,t)$, $r(t)$, $\boldsymbol{X}(\cdot,t)$ and $\kappa(\cdot,t)$ such that, for all $\boldsymbol{\omega},\boldsymbol{\eta}\in[H^1(\Gamma(t))]^3$ and $\psi,\varphi,\chi\in L^2(\Gamma(t))$,
\begin{subequations}\label{eq: aniso-sav}
    \begin{align}
        \shortintertext{\textit{Computation of geometric quantities:}}
        &\left(\boldsymbol{H}_\gamma,\boldsymbol{\omega}\right)_{\Gamma(t)}=\left(\left(\gamma(\boldsymbol{n})I_3-\boldsymbol{n}\boldsymbol\xi^T\right)\nabla_{\Gamma}\boldsymbol{X},\nabla_{\Gamma}\boldsymbol{\omega}\right)_{\Gamma(t)}, \label{eq: aniso-sav-bH}\\
        &\left(\mu,\psi\right)_{\Gamma(t)}=\left(\boldsymbol{H}_\gamma\cdot\boldsymbol{n},\psi\right)_{\Gamma(t)}; \label{eq: aniso-sav-mu}\\
        \shortintertext{\textit{SAV approach:}}
        &\left(V,\varphi\right)_{\Gamma(t)}=-\frac{r}{\sqrt{W(\Gamma(t))}}\left(\mu,\varphi\right)_{\Gamma(t)}, \label{eq: aniso-sav-V}\\
        &\frac{\mathrm{d}}{\mathrm{d}t} r=\frac{1}{2\sqrt{W(\Gamma(t))}}\left(\mu,V\right)_{\Gamma(t)}; \label{eq: aniso-sav-r}\\
        \shortintertext{\textit{Surface update:}}
        &\left(\partial_t\boldsymbol{X}\cdot\boldsymbol{n},\chi\right)_{\Gamma(t)}=\left(V,\chi\right)_{\Gamma(t)}, \label{eq: aniso-sav-mdr1}\\
        &\left(\kappa\boldsymbol{n},\boldsymbol{\eta}\right)_{\Gamma(t)}+\left(\nabla_{\Gamma}\partial_t\boldsymbol{X},\nabla_{\Gamma}\boldsymbol{\eta}\right)_{\Gamma(t)}=0. \label{eq: aniso-sav-mdr2}
    \end{align}
\end{subequations}

Similar to \eqref{eq: full}, we propose the full discretization of \eqref{eq: aniso-sav} as follows: Given $\mu_h^0$, $r^0$, $r^1$, $\boldsymbol{X}^0$ and $\boldsymbol{X}^1$, for $m\geq1$, find $\boldsymbol{H}_{\gamma,h}^m\in[\mathbb{K}^m]^3$, $\mu_h^m\in\mathbb{K}^m$, $V_h^{m+1}\in\widetilde{\mathbb{K}}^{m+1}$, $r^{m+1}\in\mathbb{R}$, $\boldsymbol{X}^{m+1}\in[\widetilde{\mathbb{K}}^{m+1}]^3$ and $\kappa_h^{m+1}\in\widetilde{\mathbb{K}}^{m+1}$ such that, for all $\boldsymbol{\omega}_h\in[\mathbb{K}^m]^3$, $\psi_h\in\mathbb{K}^m$, $\varphi_h,\chi_h\in\widetilde{\mathbb{K}}^{m+1}$ and $\boldsymbol{\eta}_h\in[\widetilde{\mathbb{K}}^{m+1}]^3$,
\begin{subequations}\label{eq: aniso}
    \begin{align}
        \shortintertext{\textit{Computation of geometric quantities:}}
        &\left(\boldsymbol{H}_{\gamma,h}^m,\boldsymbol{\omega}_h\right)_{\Gamma^m}=\left(\left(\gamma(\boldsymbol{n}^m)I_3-\boldsymbol{n}^m(\boldsymbol\xi^m)^T\right)\nabla_{\Gamma^m}\boldsymbol{X}^m,\nabla_{\Gamma^m}\boldsymbol{\omega}_h\right)_{\Gamma^m}, \label{eq: aniso-bH}\\
        &\left(\mu_h^m,\psi_h\right)_{\Gamma^m}=\left(\boldsymbol{H}_{\gamma,h}^m\cdot\boldsymbol{n}^m,
        \psi_h\right)_{\Gamma^m}; \label{eq: aniso-mu}\\
        \shortintertext{\textit{SAV approach:}}
        &\left(V_h^{m+1},\varphi_h\right)_{\widetilde{\Gamma}^{m+1}}=-\frac{r^{m+1}}{\sqrt{W(\widetilde{\Gamma}^{m+1})}}\left(2\mu_h^m-\mu_h^{m-1},\varphi_h\right)_{\widetilde{\Gamma}^{m+1}}, \label{eq: aniso-V}\\
        &\frac{3r^{m+1}-4r^m+r^{m-1}}{2\tau}=\frac{1}{2\sqrt{W(\widetilde{\Gamma}^{m+1})}}
        \left(2\mu_h^m-\mu_h^{m-1},V_h^{m+1}\right)_{\widetilde{\Gamma}^{m+1}}; \label{eq: aniso-r}\\
        \shortintertext{\textit{Surface update:}}
        &\left(\frac{3\boldsymbol{X}^{m+1}-4\boldsymbol{X}^m+\boldsymbol{X}^{m-1}}{2\tau}\cdot\widetilde{\boldsymbol{n}}^{m+1},\chi_h\right)_{\widetilde{\Gamma}^{m+1}}=\left(V_h^{m+1},\chi_h\right)_{\widetilde{\Gamma}^{m+1}}, \label{eq: aniso-mdr1}\\
        &\left(\kappa_h^{m+1}\widetilde{\boldsymbol{n}}^{m+1},\boldsymbol{\eta}_h\right)_{\widetilde{\Gamma}^{m+1}}\nonumber\\
        &\qquad+\left(\nabla_{\widetilde{\Gamma}^{m+1}}\frac{3\boldsymbol{X}^{m+1}-
        4\boldsymbol{X}^m+\boldsymbol{X}^{m-1}}{2\tau},\nabla_{\widetilde{\Gamma}^{m+1}}
        \boldsymbol{\eta}_h\right)_{\widetilde{\Gamma}^{m+1}}=0; \label{eq: aniso-mdr2}
    \end{align}
\end{subequations}
where $\boldsymbol{n}^m$ and $\widetilde{\boldsymbol{n}}^{m+1}$ are the outward unit normal vectors of $\Gamma^m$ and $\widetilde{\Gamma}^{m+1}$, respectively, and $\boldsymbol\xi^m:=\nabla\gamma(\boldsymbol{n}^m)$.

Similar to Theorem~\ref{thm: energy}, we obtain the unconditional energy stability for $m\geq1$
\begin{equation}\label{eq: energy-aniso}
    \begin{aligned}
        &\left((r^{m+1})^2+(2r^{m+1}-r^m)^2\right)-\left((r^m)^2+(2r^m-r^{m-1})^2\right)\\
        &=-(r^{m+1}-2r^m+r^{m-1})^2-2\tau\lVert V_h^{m+1}\rVert^2_{L^2(\widetilde{\Gamma}^{m+1})}\leq0.
    \end{aligned}
\end{equation}

\subsection{For surface diffusion}\label{sec: ext-sd}

Surface diffusion $V=\Delta_{\Gamma} H$ is the $H^{-1}$-gradient flow of the area $|\Gamma|$, and it also preserves the enclosed volume \cite{BaoZhao2021SINUM}.

For a general $H^{-1}$-gradient flow $V=\Delta_{\Gamma}\mu$ with the energy functional $W(\Gamma)$ and its first variation $\mu$, a commonly used SAV approach is the constant SAV (CSAV) approach \cite{ZhangQuanWang2026CMAME}. By introducing $r(t)$ with $r(0)=1$ and a parameter $\alpha>0$, it is reformulated as
\begin{equation}\label{eq: ext-csav}
    V=r\Delta_{\Gamma}\mu,\qquad \frac{\mathrm{d}}{\mathrm{d}t} r=\alpha\left(r\int_{\Gamma(t)}\mu V-\frac{\mathrm{d}}{\mathrm{d}t} W(\Gamma(t))\right).
\end{equation}

Using the geometric equations \eqref{eq: aniso-geo} with $\gamma(\boldsymbol{n})=1$, the SAV approach \eqref{eq: ext-csav}, and the surface update by the MDR tangential velocity \eqref{eq: mdr} with the averaged normal vectors in \cite{BaoZhao2021SINUM}, we propose the full discretization of surface diffusion as follows: Given $r^0$, $r^1$, $\boldsymbol{X}^0$ and $\boldsymbol{X}^1$, for $m\geq1$, find $\boldsymbol{H}_h^{m+1}\in[\widetilde{\mathbb{K}}^{m+1}]^3$, $H_h^{m+1}\in\widetilde{\mathbb{K}}^{m+1}$, $V_h^{m+1}\in\widetilde{\mathbb{K}}^{m+1}$, $r^{m+1}\in\mathbb{R}$, $\boldsymbol{X}^{m+1}\in[\widetilde{\mathbb{K}}^{m+1}]^3$ and $\kappa_h^{m+1}\in\widetilde{\mathbb{K}}^{m+1}$ such that, for all $\varphi_h,\psi_h,\chi_h\in\widetilde{\mathbb{K}}^{m+1}$ and $\boldsymbol{\omega}_h,\boldsymbol{\eta}_h\in[\widetilde{\mathbb{K}}^{m+1}]^3$,
\begin{subequations}\label{eq: sd}
    \begin{align}
        \shortintertext{\textit{Computation of geometric quantities:}}
        &\left(\boldsymbol{H}_h^{m+1},\boldsymbol{\omega}_h\right)_{\widetilde{\Gamma}^{m+1}}=\left(\nabla_{\widetilde{\Gamma}^{m+1}}\boldsymbol{X}^{m+1},\nabla_{\widetilde{\Gamma}^{m+1}}\boldsymbol{\omega}_h\right)_{\widetilde{\Gamma}^{m+1}}, \label{eq: sd-bH}\\
        &\left(H_h^{m+1},\psi_h\right)_{\widetilde{\Gamma}^{m+1}}=\left(\boldsymbol{H}_h^{m+1}
        \cdot\widetilde{\boldsymbol{n}}^{m+1},\psi_h\right)_{\widetilde{\Gamma}^{m+1}}; \label{eq: sd-H}\\
        \shortintertext{\textit{SAV approach:}}
        &\left(V_h^{m+1},\varphi_h\right)_{\widetilde{\Gamma}^{m+1}}+(2r^m-r^{m-1})\left(\nabla_{\widetilde{\Gamma}^{m+1}}H_h^{m+1},\nabla_{\widetilde{\Gamma}^{m+1}}\varphi_h\right)_{\widetilde{\Gamma}^{m+1}}=0, \label{eq: sd-V}\\
        &\frac{3r^{m+1}-4r^m+r^{m-1}}{2\tau}=\alpha\,(2r^m-r^{m-1})\left(H_h^{m+1},V_h^{m+1}\right)_{\widetilde{\Gamma}^{m+1}}\nonumber\\
        &\qquad-\alpha\,\frac{3|\Gamma^{m+1}|-4|\Gamma^m|+|\Gamma^{m-1}|}{2\tau}; \label{eq: sd-r}\\
        \shortintertext{\textit{Surface update:}}
        &\left(\frac{3(\boldsymbol{X}^{m+1}-\boldsymbol{X}^m)\cdot\boldsymbol{n}^{m+\frac12}-(\boldsymbol{X}^m-\boldsymbol{X}^{m-1})\cdot\boldsymbol{n}^{m-\frac12}}{2\tau},\chi_h\right)_{\widetilde{\Gamma}^{m+1}}\nonumber\\
        &\qquad=\left(V_h^{m+1},\chi_h\right)_{\widetilde{\Gamma}^{m+1}}, \label{eq: sd-mdr1}\\
        &\left(\kappa_h^{m+1}\widetilde{\boldsymbol{n}}^{m+1},\boldsymbol{\eta}_h\right)_{\widetilde{\Gamma}^{m+1}}\nonumber\\
        &\qquad+\left(\nabla_{\widetilde{\Gamma}^{m+1}}\frac{3\boldsymbol{X}^{m+1}-4\boldsymbol{X}^m+
        \boldsymbol{X}^{m-1}}{2\tau},\nabla_{\widetilde{\Gamma}^{m+1}}\boldsymbol{\eta}_h
        \right)_{\widetilde{\Gamma}^{m+1}}=0; \label{eq: sd-mdr2}
    \end{align}
\end{subequations}
where for $l=m-1,m$, the averaged normal vector $\boldsymbol{n}^{l+\frac12}$ is given as
\begin{equation}\label{eq: sd-normal}
    \boldsymbol{n}^{l+\frac12}:=\frac16\left(\mathcal J(\boldsymbol{X}^l)+4\mathcal J\left(\frac{\boldsymbol{X}^l+\boldsymbol{X}^{l+1}}{2}\right)+\mathcal J(\boldsymbol{X}^{l+1})\right)
\end{equation}
with $\mathcal J(\boldsymbol{X}):=\partial_{\boldsymbol t_1}\boldsymbol{X}\times\partial_{\boldsymbol t_2}\boldsymbol{X}$, where $\{\boldsymbol t_1,\boldsymbol t_2\}$ is an orthonormal basis of the tangent space of $\widetilde{\Gamma}^{m+1}$ with $\boldsymbol t_1\times\boldsymbol t_2=\widetilde{\boldsymbol{n}}^{m+1}$.

The full discretization \eqref{eq: sd} can be solved sequentially: first \eqref{eq: sd-bH}--\eqref{eq: sd-V} and \eqref{eq: sd-mdr1}--\eqref{eq: sd-mdr2} for $\boldsymbol{X}^{m+1}$, where only $\boldsymbol{n}^{m+\frac12}$ is nonlinear, and then \eqref{eq: sd-r} for $r^{m+1}$ explicitly. If $\boldsymbol{n}^{m+\frac12}$ and $\boldsymbol{n}^{m-\frac12}$ are replaced by $\widetilde{\boldsymbol{n}}^{m+1}$, then only a linear system needs to be solved at each time step, and the energy stability in Corollary~\ref{cor: sd} still holds.

\begin{cor}[Volume conservation and energy stability]\label{cor: sd}
    Let $\boldsymbol{X}^{m+1}$ and $r^{m+1}$ be given by the solution of \eqref{eq: sd}, and $|\Omega^m|$ be the volume enclosed by $\Gamma^m$ with $|\Omega^1|=|\Omega^0|$. Then for any $\tau>0$ and $m\geq1$, it holds $|\Omega^{m+1}|=|\Omega^0|$ and
    \begin{equation}\label{eq: energy-sd}
        \begin{aligned}
            &\left(3|\Gamma^{m+1}|-|\Gamma^m|+\frac{3r^{m+1}-r^m}{\alpha}\right)-\left(3|\Gamma^m|-|\Gamma^{m-1}|+\frac{3r^m-r^{m-1}}{\alpha}\right)\\
            &=-2\tau(2r^m-r^{m-1})^2\lVert \nabla_{\widetilde{\Gamma}^{m+1}}H_h^{m+1}\rVert^2_{L^2(\widetilde{\Gamma}^{m+1})}\leq0.
        \end{aligned}
    \end{equation}
\end{cor}
\begin{proof}
    By \cite{BaoZhao2021SINUM}, it holds $|\Omega^{l+1}|-|\Omega^l|=\left((\boldsymbol{X}^{l+1}-\boldsymbol{X}^l)\cdot\boldsymbol{n}^{l+\frac12},1\right)_{\widetilde{\Gamma}^{m+1}}$ for $l=m-1,m$. Taking $\varphi_h=1$ in \eqref{eq: sd-V} and $\chi_h=1$ in \eqref{eq: sd-mdr1}, we obtain
    \begin{equation*}
        3\left(|\Omega^{m+1}|-|\Omega^m|\right)-\left(|\Omega^m|-|\Omega^{m-1}|\right)=2\tau\left(V_h^{m+1},1\right)_{\widetilde{\Gamma}^{m+1}}=0,
    \end{equation*}
    which together with $|\Omega^1|=|\Omega^0|$ gives the volume conservation. Taking $\varphi_h=(2r^m-r^{m-1})H_h^{m+1}$ in \eqref{eq: sd-V} and multiplying \eqref{eq: sd-r} by $\frac{2\tau}{\alpha}$, we get \eqref{eq: energy-sd}.
\end{proof}
\begin{rem}\label{rem: lm}
    For the mean curvature flow, the CSAV approach gives $V=-rH$ and $\frac{\mathrm{d}}{\mathrm{d}t} r=\alpha\left(r\int_{\Gamma(t)}HV-\frac{\mathrm{d}}{\mathrm{d}t}|\Gamma(t)|\right)$. As $\alpha\to\infty$, it reduces to the Lagrange multiplier approach \cite{ChengLiuShen2020CMAME}, which was applied to the mean curvature flow in \cite{KLL2026LM}.
\end{rem}

\begin{rem}\label{rem: sd-structure}
    In the geometric-SAV approach \eqref{eq: sd}, the energy stability is established by the SAV approach, and the volume conservation is established by the surface update. In contrast, in the existing SAV approaches, each structure is usually preserved by its own scalar variable \cite{ChengShen2020SISC,Sakakibara2026}.
\end{rem}

\section{Numerical results}\label{sec: num}

We test the convergence and energy stability of the geometric-SAV methods, and compare the morphological evolution of surface diffusion with other methods.

\subsection{Convergence test}\label{sec: num-conv}

We first test the convergence rate of \eqref{eq: full}. The exact solution $\Gamma(t)$ of the mean curvature flow is a sphere of radius $\sqrt{1-4t}$. We solve \eqref{eq: full} with $k=3$ up to $T=0.1$. For $m=0,1$, we interpolate the exact solution at $t_m$ and set $r^m=\sqrt{|\Gamma^m|}$, which satisfy \eqref{eq: init-err}.

\begin{figure}[htbp]
    \centering
    \includegraphics[trim=0 7 0 0,clip,width=\textwidth]{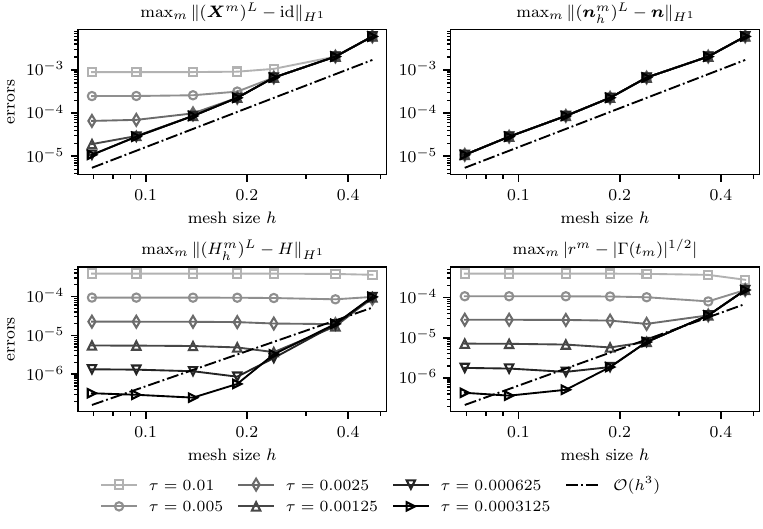}\vspace{-10pt}
    \caption{Mean curvature flow of the unit sphere by \eqref{eq: full} with $k=3$. Errors versus $h$ for different time step sizes $\tau$.}\label{fig: sphere-space}
\end{figure}

\begin{figure}[htbp]
    \centering
    \includegraphics[trim=0 7 0 0,clip,width=\textwidth]{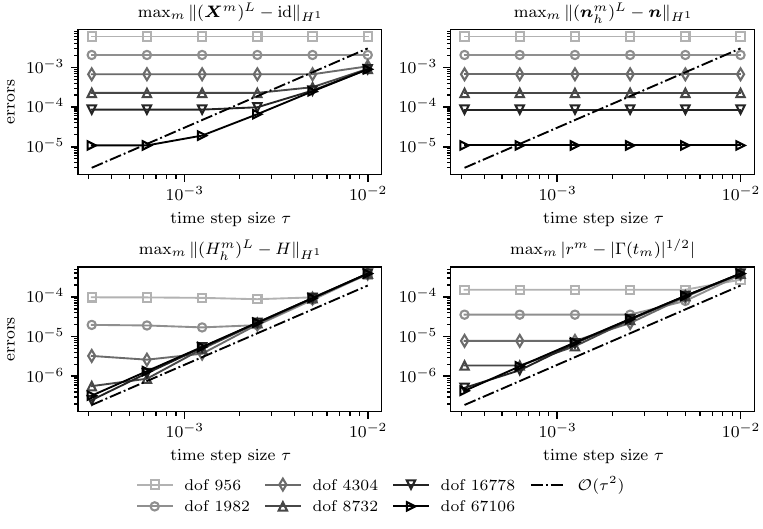}\vspace{-10pt}
    \caption{Errors versus $\tau$ on different meshes.}\label{fig: sphere-time}
\end{figure}

Figures~\ref{fig: sphere-space} and~\ref{fig: sphere-time} show the errors versus $h$ and $\tau$, respectively. As in \eqref{eq: err-bound}, we use the $H^1$-norm for $\boldsymbol{X}$, $\boldsymbol{n}$ and $H$ and the absolute value for $r$. Here $h$ is the maximum edge length of the initial mesh and ``dof'' denotes the dimension of $\mathbb{K}(\Gamma_h^0)$.

It can be seen from Figure~\ref{fig: sphere-space} that the errors decrease at the order $\mathcal{O}(h^3)$ until the temporal error dominates, and from Figure~\ref{fig: sphere-time} that the errors decrease at the order $\mathcal{O}(\tau^2)$ until the spatial error dominates. This confirms the optimal error bound $\mathcal{O}(h^k+\tau^2)$ in Theorem~\ref{thm: error}.

\subsection{Energy dissipation and volume conservation}

We define the modified discrete energy by $E^0=W(\Gamma^0)$ and, for $m\geq1$,
\begin{equation*}
    E^m:=\begin{cases}
        \dfrac{(r^m)^2+(2r^m-r^{m-1})^2}{2}, & \text{for \eqref{eq: full} and \eqref{eq: aniso}},\\[6pt]
        \dfrac{3|\Gamma^m|-|\Gamma^{m-1}|}{2}+\dfrac{3r^m-r^{m-1}-2}{2\alpha}, & \text{for \eqref{eq: sd}}.
    \end{cases}
\end{equation*}
We use the backward Euler method for the first time step and solve the nonlinear system in \eqref{eq: sd} by a fixed-point iteration with tolerance $10^{-14}$.

For the mean curvature flow, we take $h=0.1$, $k=2$ and $T=0.04$. The initial surface is a dumbbell (cf.~\cite{KLL2019NM}) given by
\begin{equation*}
    x^2+y^2=(4-z^2)\,\frac{z_0^4/64+z^4/3}{z_0^4+z^4},\qquad z_0=0.8.
\end{equation*}
For the anisotropic mean curvature flow, we start from the unit sphere and take $\gamma(\boldsymbol{n})=\sqrt{n_1^2+4n_2^2+4n_3^2}$ (cf.~\cite{DGK2025}), $h=0.2$, $k=1$ and $T=0.1$. For surface diffusion, we start from a $1\times1\times12$ cuboid (cf.~\cite{BaoZhao2021SINUM}) and take $h=0.2$, $k=1$, $\alpha=10^{-5}$ and $T=0.66$.

\begin{figure}[htbp]
    \centering
    \includegraphics[width=\textwidth]{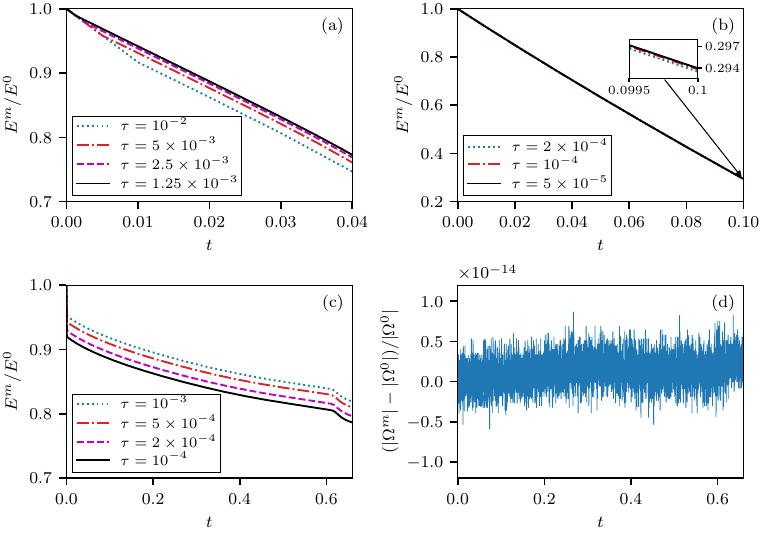}\vspace{-10pt}
    \caption{Normalized modified discrete energy $E^m/E^0$ versus $t$ for different time step sizes $\tau$: (a) the mean curvature flow of the dumbbell by \eqref{eq: full}, (b) the anisotropic mean curvature flow of the unit sphere by \eqref{eq: aniso}, and (c) surface diffusion of the $1\times1\times12$ cuboid by \eqref{eq: sd}. (d) Relative volume change versus $t$ for (c) with $\tau=10^{-4}$.}\label{fig: energy}
\end{figure}

Figure~\ref{fig: energy}(a)--(c) shows that $E^m/E^0$ decreases monotonically for all the time step sizes tested, in agreement with \eqref{eq: energy decay, discrete I}, \eqref{eq: energy-aniso} and \eqref{eq: energy-sd}. For surface diffusion, as shown in Figure~\ref{fig: energy}(d), the relative volume change $(|\Omega^m|-|\Omega^0|)/|\Omega^0|$ remains below $10^{-14}$, confirming the volume conservation in Corollary~\ref{cor: sd}.

\subsection{Morphological evolution}\label{sec: num-evo}

Finally, we compare the geometric-SAV approach \eqref{eq: sd} with the structure-preserving PFEM (SP-PFEM) \cite{BaoZhao2021SINUM} and dual-MDR \cite{GaoLiTang2026} for surface diffusion of the $1\times1\times12$ cuboid. We use the same initial mesh with $h=0.2$ and $k=1$ for all three methods.

\begin{figure}[htbp]
    \centering
    \begin{methodbox}{(a) SP-PFEM \cite{BaoZhao2021SINUM}}
        \includegraphics[trim=8 4 8 4,clip,scale=0.610]{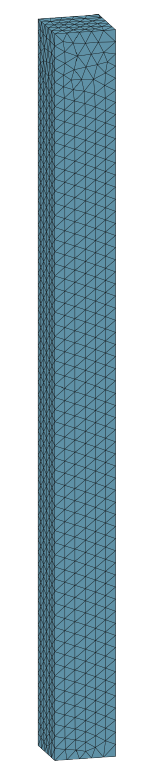}\hfill
        \includegraphics[trim=7 4 7 4,clip,scale=0.610]{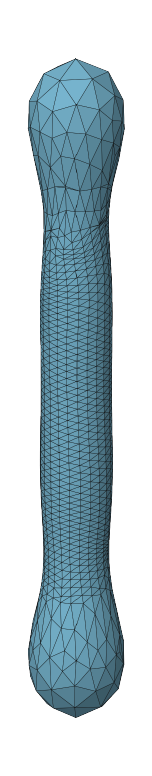}\hfill
        \includegraphics[trim=6 4 6 4,clip,scale=0.610]{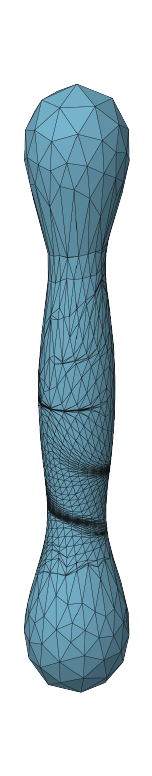}\\[3pt]
        \includegraphics[trim=8 4 8 4,clip,scale=0.610]{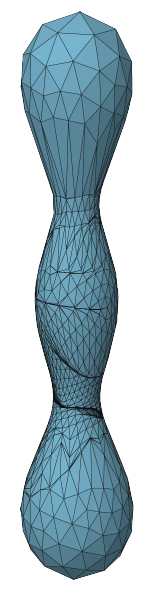}\hspace*{\fill}
    \end{methodbox}\hfill
    \begin{methodbox}{(b) dual-MDR \cite{GaoLiTang2026}}
        \includegraphics[trim=8 4 8 4,clip,scale=0.610]{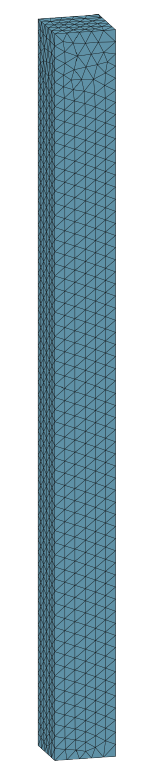}\hfill
        \includegraphics[trim=7 4 7 4,clip,scale=0.610]{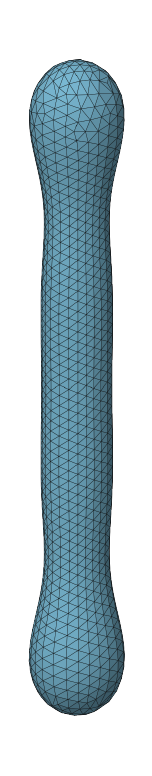}\hfill
        \includegraphics[trim=6 4 6 4,clip,scale=0.610]{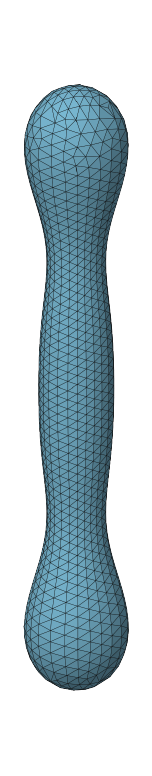}\\[3pt]
        \includegraphics[trim=8 4 8 4,clip,scale=0.610]{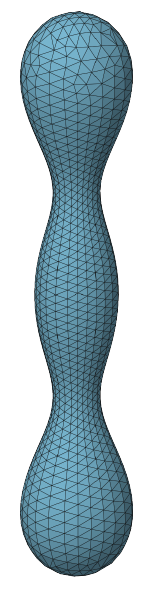}\hfill
        \includegraphics[trim=7 4 7 4,clip,scale=0.610]{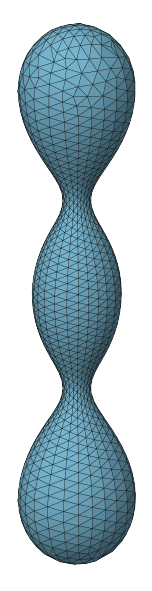}\hfill
        \includegraphics[trim=6 4 6 4,clip,scale=0.610]{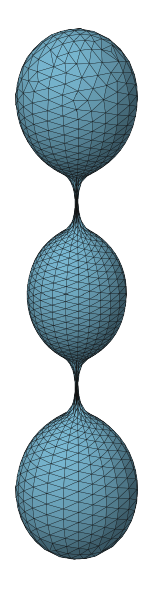}
    \end{methodbox}\hfill
    \begin{methodbox}{(c) geometric-SAV \eqref{eq: sd}}
        \includegraphics[trim=8 4 8 4,clip,scale=0.610]{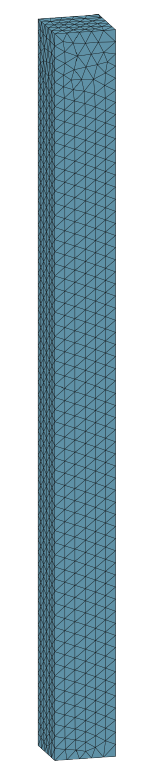}\hfill
        \includegraphics[trim=7 4 7 4,clip,scale=0.610]{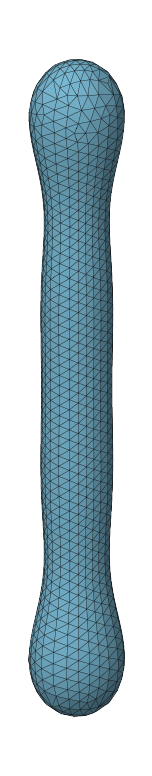}\hfill
        \includegraphics[trim=6 4 6 4,clip,scale=0.610]{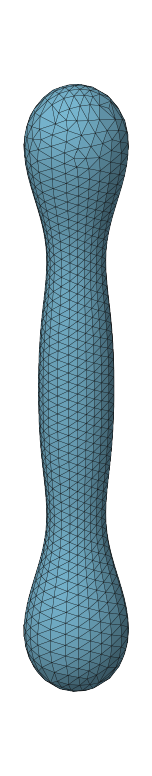}\\[3pt]
        \includegraphics[trim=8 4 8 4,clip,scale=0.610]{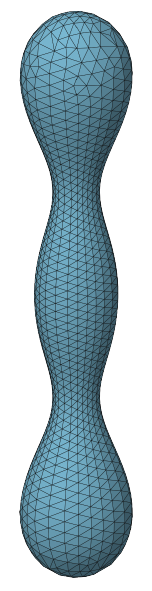}\hfill
        \includegraphics[trim=7 4 7 4,clip,scale=0.610]{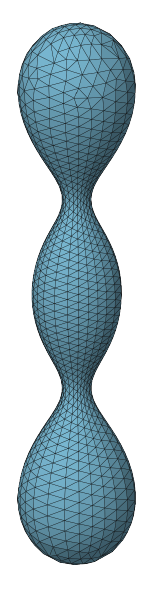}\hfill
        \includegraphics[trim=6 4 6 4,clip,scale=0.610]{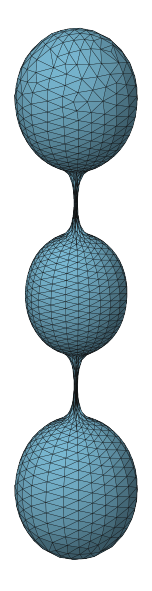}
    \end{methodbox}
    \caption{Surface diffusion of a $1\times1\times12$ cuboid, $\tau=10^{-4}$, at $t=0,\,0.15,\,0.3$ (top, from left to right) and $t=0.47,\,0.6,\,0.66$ (bottom). The computation by SP-PFEM with $\tau=10^{-4}$ breaks down before $t=0.6$.}\label{fig: sd12-evo}
\end{figure}

Figure~\ref{fig: sd12-evo} shows the evolutions with $\tau=10^{-4}$. Two balls form at the ends of the cuboid, then another ball forms in the middle, and finally the surface is about to pinch off at the two necks. The three methods give similar shapes before $t=0.47$. However, the mesh points of SP-PFEM cluster, and the computation breaks down before $t=0.6$. In contrast, since the tangential velocity can be chosen freely in the geometric-SAV approach, we use the MDR tangential velocity \eqref{eq: mdr} as in dual-MDR, and the mesh points remain well distributed until the pinch-off. Therefore, the geometric-SAV approach computes the evolution well up to the pinch-off as dual-MDR.

\begin{figure}[!htbp]
    \centering
    \begin{methodbox}{(a) SP-PFEM \cite{BaoZhao2021SINUM}}
        \includegraphics[trim=4 4 4 4,clip,scale=0.890]{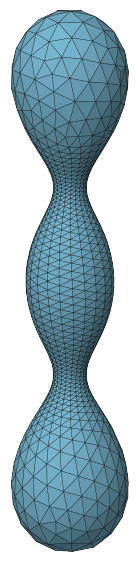}\hfill
        \includegraphics[trim=4 4 4 4,clip,scale=0.890]{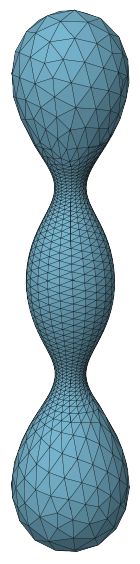}\\[3pt]
        \includegraphics[trim=4 4 4 4,clip,scale=0.890]{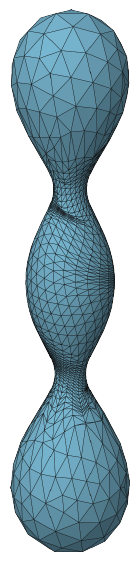}\hspace*{\fill}
    \end{methodbox}\hfill
    \begin{methodbox}{(b) dual-MDR \cite{GaoLiTang2026}}
        \includegraphics[trim=4 4 4 4,clip,scale=0.890]{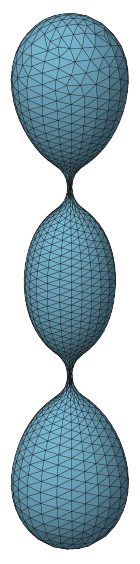}\hfill
        \includegraphics[trim=4 4 4 4,clip,scale=0.890]{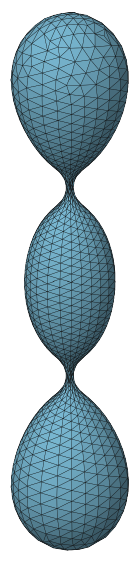}\\[3pt]
        \includegraphics[trim=4 4 4 4,clip,scale=0.890]{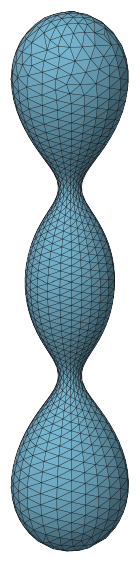}\hfill
        \includegraphics[trim=4 4 4 4,clip,scale=0.890]{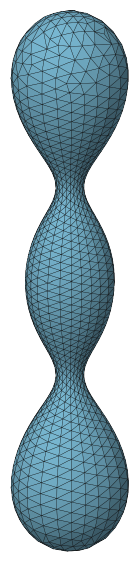}
    \end{methodbox}\hfill
    \begin{methodbox}{(c) geometric-SAV \eqref{eq: sd}}
        \includegraphics[trim=4 4 4 4,clip,scale=0.890]{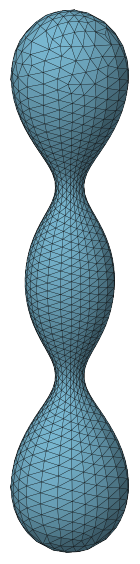}\hfill
        \includegraphics[trim=4 4 4 4,clip,scale=0.890]{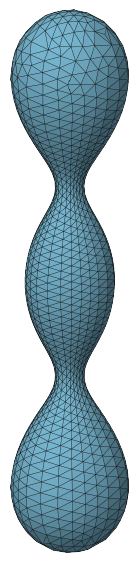}\\[3pt]
        \includegraphics[trim=4 4 4 4,clip,scale=0.890]{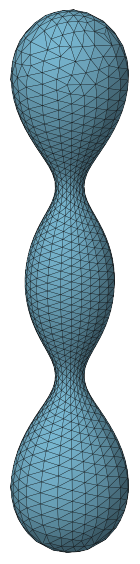}\hfill
        \includegraphics[trim=4 4 4 4,clip,scale=0.890]{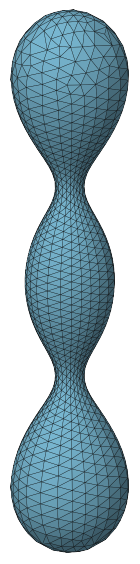}
    \end{methodbox}
    \caption{Surface diffusion of a $1\times1\times12$ cuboid at $t=0.6$, $\tau=10^{-3},\,5\times10^{-4}$ (top, from left to right) and $\tau=2\times10^{-4},\,10^{-4}$ (bottom). The computation by SP-PFEM with $\tau=10^{-4}$ breaks down before $t=0.6$.}\label{fig: sd12-tau}
\end{figure}

Figure~\ref{fig: sd12-tau} compares the surfaces at $t=0.6$ for different $\tau$. Since SP-PFEM and the geometric-SAV approach conserve the volume, each of them gives almost the same surfaces for different $\tau$. However, for SP-PFEM, the mesh degenerates as $\tau$ decreases, and the computation with $\tau=10^{-4}$ breaks down before $t=0.6$. We observe that SP-PFEM works well only with large $\tau$. In contrast, dual-MDR does not conserve the volume, and its necks with $\tau=10^{-3}$ and $5\times10^{-4}$ are much thinner than those with smaller $\tau$. Thus dual-MDR is accurate only with small $\tau$. Meanwhile, the geometric-SAV approach gives accurate results with both large and small time step sizes, while maintaining good mesh quality and energy stability.

\newpage
\enlargethispage{\baselineskip}
\section{Conclusions}\label{sec: concl}

We proposed a geometric-SAV approach for developing energy-stable numerical methods for geometric flows. For the mean curvature flow, we constructed a linear, uniquely solvable, second-order in time and unconditionally energy-stable full discretization and established optimal error bounds. We also extended the approach to the anisotropic mean curvature flow and surface diffusion.

A key feature of the geometric-SAV approach is that the energy stability is separated from the computation of geometric quantities and the surface update. Thus the geometric equations and tangential velocities of existing methods can be directly adopted without losing the energy stability. Moreover, their error analysis can be directly utilized, and only the normal velocity and the scalar auxiliary variable need to be estimated as in the SAV approach. In this sense, the geometric-SAV approach provides a general framework, which brings together the numerical methods and analysis for geometric flows and the SAV techniques for gradient flows.

\section*{Disclosure on AI Use}
The authors used generative AI tools to improve the language, check mathematical derivations, and assist with debugging the numerical code. The authors assume responsibility for all content.

\bibliographystyle{siamplain}
\bibliography{refs}

@article{DDE2005Acta,
  author  = {K. Deckelnick and G. Dziuk and C. M. Elliott},
  title   = {Computation of geometric partial differential equations and mean curvature flow},
  journal = {Acta Numer.},
  volume  = {14},
  year    = {2005},
  pages   = {139--232}
}

@incollection{BGN2020Handbook,
  author    = {J. W. Barrett and H. Garcke and R. N{\"u}rnberg},
  title     = {Parametric finite element approximations of curvature-driven interface evolutions},
  booktitle = {Handb. Numer. Anal.},
  volume    = {21},
  publisher = {Elsevier},
  year      = {2020},
  pages     = {275--423}
}

@article{Dziuk1991NM,
  author  = {G. Dziuk},
  title   = {An algorithm for evolutionary surfaces},
  journal = {Numer. Math.},
  volume  = {58},
  year    = {1991},
  pages   = {603--611}
}

@article{BGN2007JCP,
  author  = {J. W. Barrett and H. Garcke and R. N{\"u}rnberg},
  title   = {A parametric finite element method for fourth order geometric evolution equations},
  journal = {J. Comput. Phys.},
  volume  = {222},
  year    = {2007},
  pages   = {441--467}
}

@article{BGN2008JCP,
  author  = {J. W. Barrett and H. Garcke and R. N{\"u}rnberg},
  title   = {On the parametric finite element approximation of evolving hypersurfaces in $\mathbb{R}^3$},
  journal = {J. Comput. Phys.},
  volume  = {227},
  year    = {2008},
  pages   = {4281--4307}
}

@article{BGN2008NManiso,
  author  = {J. W. Barrett and H. Garcke and R. N{\"u}rnberg},
  title   = {A variational formulation of anisotropic geometric evolution equations in higher dimensions},
  journal = {Numer. Math.},
  volume  = {109},
  year    = {2008},
  pages   = {1--44}
}

@article{KLL2019NM,
  author  = {B. Kov{\'a}cs and B. Li and C. Lubich},
  title   = {A convergent evolving finite element algorithm for mean curvature flow of closed surfaces},
  journal = {Numer. Math.},
  volume  = {143},
  year    = {2019},
  pages   = {797--853}
}

@article{KLL2021Willmore,
  author  = {B. Kov{\'a}cs and B. Li and C. Lubich},
  title   = {A convergent evolving finite element algorithm for {W}illmore flow of closed surfaces},
  journal = {Numer. Math.},
  volume  = {149},
  year    = {2021},
  pages   = {595--643}
}

@article{Kovacs2018IMA,
  author  = {B. Kov{\'a}cs},
  title   = {High-order evolving surface finite element method for parabolic problems on evolving surfaces},
  journal = {IMA J. Numer. Anal.},
  volume  = {38},
  year    = {2018},
  pages   = {430--459}
}

@article{HuLi2022NM,
  author  = {J. Hu and B. Li},
  title   = {Evolving finite element methods with an artificial tangential velocity for mean curvature flow and {W}illmore flow},
  journal = {Numer. Math.},
  volume  = {152},
  year    = {2022},
  pages   = {127--181}
}

@misc{KLL2026LM,
  author = {B. Kov{\'a}cs and B. Li and C. Lubich},
  title  = {Structure-preserving {L}agrange-multiplier methods for mean curvature flow and their error bounds},
  note   = {arXiv:2607.14787},
  year   = {2026}
}

@article{GGLT2026SISC,
  author  = {G. Gao and H. Garcke and B. Li and R. Tang},
  title   = {An energy-stable minimal deformation rate scheme for mean curvature flow and surface diffusion},
  journal = {SIAM J. Sci. Comput.},
  volume  = {48},
  year    = {2026},
  pages   = {A103--A131}
}

@misc{GaoLiTang2026,
  author = {G. Gao and B. Li and R. Tang},
  title  = {Dual formulations of geometric curvature flows and their discretizations},
  note   = {arXiv:2604.18288},
  year   = {2026}
}

@misc{LZ26,
  author = {Xiaoxiao Liu and Quan Zhao},
  title  = {A minimizing-movement framework for geometric gradient flows with admissible tangential motion},
  note   = {arXiv:2606.18177},
  year   = {2026}
}

@article{GJSZ2025SISC,
  author  = {H. Garcke and W. Jiang and C. Su and G. Zhang},
  title   = {Structure-preserving parametric finite element method for surface diffusion based on {L}agrange multiplier approaches},
  journal = {SIAM J. Sci. Comput.},
  volume  = {47},
  year    = {2025},
  pages   = {A1983--A2011}
}

@misc{ZhangAndrewsFarrell2026,
  author = {G. Zhang and B. D. Andrews and P. E. Farrell},
  title  = {Arbitrary-order structure-preserving discretizations for geometric curvature flows},
  note   = {arXiv:2605.20371},
  year   = {2026}
}

@misc{Li2026BGNcurve,
  author = {Y. Li},
  title  = {Convergence of the original {BGN} method for mean curvature flow},
  note   = {arXiv:2609.25402},
  year   = {2026}
}

@misc{Li2026BGNsurf,
  author = {Y. Li},
  title  = {Convergence of isoparametric {BGN} methods for mean curvature flow of closed surfaces with high-order finite elements},
  note   = {arXiv:2610.08972},
  year   = {2026}
}

@article{BaoZhao2021SINUM,
  author  = {W. Bao and Q. Zhao},
  title   = {A structure-preserving parametric finite element method for surface diffusion},
  journal = {SIAM J. Numer. Anal.},
  volume  = {59},
  year    = {2021},
  pages   = {2775--2799}
}

@article{BaoJiangLi2023SINUM,
  author  = {W. Bao and W. Jiang and Y. Li},
  title   = {A symmetrized parametric finite element method for anisotropic surface diffusion of closed curves},
  journal = {SIAM J. Numer. Anal.},
  volume  = {61},
  year    = {2023},
  pages   = {617--641}
}

@article{BaoLi2023SISC,
  author  = {W. Bao and Y. Li},
  title   = {A symmetrized parametric finite element method for anisotropic surface diffusion in three dimensions},
  journal = {SIAM J. Sci. Comput.},
  volume  = {45},
  year    = {2023},
  pages   = {A1438--A1461}
}

@article{BaoLi2025MCOM,
  author  = {W. Bao and Y. Li},
  title   = {A unified structure-preserving parametric finite element method for anisotropic surface diffusion},
  journal = {Math. Comp.},
  volume  = {94},
  year    = {2025},
  pages   = {2113--2149}
}

@article{BaoLi2025SINUM,
  author  = {W. Bao and Y. Li},
  title   = {An energy-stable parametric finite element method for the planar {W}illmore flow},
  journal = {SIAM J. Numer. Anal.},
  volume  = {63},
  year    = {2025},
  pages   = {103--121}
}

@article{GNZ2025JSC,
  author  = {H. Garcke and R. N{\"u}rnberg and Q. Zhao},
  title   = {Stable fully discrete finite element methods with {BGN} tangential motion for {W}illmore flow of planar curves},
  journal = {J. Sci. Comput.},
  volume  = {105},
  year    = {2025},
  pages   = {45}
}

@article{GNZ2026SISC,
  author  = {H. Garcke and R. N{\"u}rnberg and Q. Zhao},
  title   = {An energy-stable parametric finite element method for {W}illmore flow with normal--tangential velocity splitting},
  journal = {SIAM J. Sci. Comput.},
  volume  = {48},
  year    = {2026},
  pages   = {A1235--A1259}
}

@article{Huisken1984JDG,
  author  = {G. Huisken},
  title   = {Flow by mean curvature of convex surfaces into spheres},
  journal = {J. Differential Geom.},
  volume  = {20},
  year    = {1984},
  pages   = {237--266}
}

@book{Mantegazza2011,
  author    = {C. Mantegazza},
  title     = {Lecture Notes on Mean Curvature Flow},
  series    = {Progr. Math.},
  volume    = {290},
  publisher = {Birkh{\"a}user},
  address   = {Basel},
  year      = {2011}
}

@article{ShenXuYang2018JCP,
  author  = {J. Shen and J. Xu and J. Yang},
  title   = {The scalar auxiliary variable ({SAV}) approach for gradient flows},
  journal = {J. Comput. Phys.},
  volume  = {353},
  year    = {2018},
  pages   = {407--416}
}

@article{ShenXuYang2019SIREV,
  author  = {J. Shen and J. Xu and J. Yang},
  title   = {A new class of efficient and robust energy stable schemes for gradient flows},
  journal = {SIAM Rev.},
  volume  = {61},
  year    = {2019},
  pages   = {474--506}
}

@article{ChengShen2020SISC,
  author  = {Q. Cheng and J. Shen},
  title   = {Global constraints preserving scalar auxiliary variable schemes for gradient flows},
  journal = {SIAM J. Sci. Comput.},
  volume  = {42},
  year    = {2020},
  pages   = {A2489--A2513}
}

@article{ChengLiuShen2020CMAME,
  author  = {Q. Cheng and C. Liu and J. Shen},
  title   = {A new {L}agrange multiplier approach for gradient flows},
  journal = {Comput. Methods Appl. Mech. Engrg.},
  volume  = {367},
  year    = {2020},
  pages   = {113070}
}

@misc{Sakakibara2026,
  author = {K. Sakakibara},
  title  = {A stabilized dual-{SAV} parametric finite element framework for constrained planar geometric flows with mesh regularization},
  note   = {arXiv:2605.11721},
  year   = {2026}
}

@article{Demlow2009,
  author  = {A. Demlow},
  title   = {Higher-order finite element methods and pointwise error estimates for elliptic problems on surfaces},
  journal = {SIAM J. Numer. Anal.},
  volume  = {47},
  year    = {2009},
  pages   = {805--827}
}

@article{ZhangQuanWang2026CMAME,
  author  = {J. Zhang and C. Quan and X. Wang},
  title   = {A relaxed {L}agrange multiplier approach for phase field models},
  journal = {Comput. Methods Appl. Mech. Engrg.},
  volume  = {454},
  year    = {2026},
  pages   = {118871}
}

@article{Yang2016JCP,
  author  = {X. Yang},
  title   = {Linear, first and second-order, unconditionally energy stable numerical schemes for the phase field model of homopolymer blends},
  journal = {J. Comput. Phys.},
  volume  = {327},
  pages   = {294--316},
  year    = {2016}
}

@article{YangZhaoWangShen2017M3AS,
  author  = {X. Yang and J. Zhao and Q. Wang and J. Shen},
  title   = {Numerical approximations for a three-component {C}ahn--{H}illiard phase-field model based on the invariant energy quadratization method},
  journal = {Math. Models Methods Appl. Sci.},
  volume  = {27},
  year    = {2017},
  pages   = {1993--2030}
}

@misc{GLNZ2026IEQ,
  author = {H. Garcke and Y. Li and R. N{\"u}rnberg and Q. Zhao},
  title  = {A geometric-{IEQ} approach for curvature-driven flows},
  note   = {arXiv:2611.30832},
  year   = {2026}
}

@article{Mullins1957,
  author  = {W. W. Mullins},
  title   = {Theory of thermal grooving},
  journal = {J. Appl. Phys.},
  volume  = {28},
  year    = {1957},
  pages   = {333--339}
}

@article{Thompson2012,
  author  = {C. V. Thompson},
  title   = {Solid-state dewetting of thin films},
  journal = {Annu. Rev. Mater. Res.},
  volume  = {42},
  year    = {2012},
  pages   = {399--434}
}

@article{Helfrich1973,
  author  = {W. Helfrich},
  title   = {Elastic properties of lipid bilayers: theory and possible experiments},
  journal = {Z. Naturforsch. C},
  volume  = {28},
  year    = {1973},
  pages   = {693--703}
}

@article{ElliottFritz2016,
  author  = {C. M. Elliott and H. Fritz},
  title   = {On algorithms with good mesh properties for problems with moving boundaries based on the harmonic map heat flow and the {D}e{T}urck trick},
  journal = {SMAI J. Comput. Math.},
  volume  = {2},
  year    = {2016},
  pages   = {141--176}
}

@article{ElliottFritz2017,
  author  = {C. M. Elliott and H. Fritz},
  title   = {On approximations of the curve shortening flow and of the mean curvature flow based on the {D}e{T}urck trick},
  journal = {IMA J. Numer. Anal.},
  volume  = {37},
  year    = {2017},
  pages   = {543--603}
}

@article{BaoLiWang2025Willmore,
  author = {W. Bao and Y. Li and D. Wang},
  title  = {An energy-stable parametric finite element method for the {W}illmore flow in three dimensions},
  journal = {Numer. Math., to appear}
}

@misc{BaoLiWang2026,
  author = {W. Bao and Y. Li and D. Wang},
  title  = {Arbitrarily high-order structure-preserving parametric finite element methods for geometric {PDE}s via local pullback flow maps},
  note   = {arXiv:2610.04389},
  year   = {2026}
}

@misc{LiYan2026,
  author = {X. Li and Y. Yan},
  title  = {A unified framework for first- and second-order energy-stable parametric finite element methods for planar {W}illmore flow},
  note   = {arXiv:2611.17700},
  year   = {2026}
}

@misc{DGK2025,
  author = {K. Deckelnick and H. Garcke and B. Kov{\'a}cs},
  title  = {Error estimates for a surface finite element method for anisotropic mean curvature flow},
  note   = {arXiv:2508.01078},
  year   = {2025}
}

@article{JiangZhao2019,
  author  = {W. Jiang and Q. Zhao},
  title   = {Sharp-interface approach for simulating solid-state dewetting in two dimensions: a {C}ahn--{H}offman $\boldsymbol{\xi}$-vector formulation},
  journal = {Phys. D},
  volume  = {390},
  year    = {2019},
  pages   = {69--83}
}

@article{ZhaoJiangBao2020SISC,
  author  = {Q. Zhao and W. Jiang and W. Bao},
  title   = {A parametric finite element method for solid-state dewetting problems in three dimensions},
  journal = {SIAM J. Sci. Comput.},
  volume  = {42},
  year    = {2020},
  pages   = {B327--B352}
}
\end{document}